\documentclass[a4paper,12pt]{amsart}
\usepackage[T1]{fontenc}
\usepackage{lmodern}
\usepackage{amsmath,amssymb,amsthm,mathtools}
\usepackage{booktabs,array,longtable,tabularx}
\usepackage{graphicx}
\usepackage{tikz}
\usetikzlibrary{arrows.meta,positioning,calc,fit,backgrounds}
\usepackage{enumitem,needspace}
\usepackage{flafter}
\usepackage[section]{placeins}
\usepackage[unicode,hidelinks,bookmarksnumbered=true]{hyperref}
\usepackage{bookmark}
\hypersetup{pdftitle={Ueda-type linearization of global complete intersections in compact K\"ahler manifolds},
pdfsubject={Uniform estimates for Laurent principal parts},
pdfauthor={Takayuki Koike and Masakazu Takakura}}

\theoremstyle{plain}
\newtheorem{theorem}{Theorem}[section]
\newtheorem{proposition}[theorem]{Proposition}
\newtheorem{lemma}[theorem]{Lemma}
\newtheorem{corollary}[theorem]{Corollary}

\theoremstyle{definition}
\newtheorem{definition}[theorem]{Definition}
\newtheorem{example}[theorem]{Example}

\numberwithin{equation}{section}
\DeclareMathOperator{\Res}{Res}

\DeclareMathOperator{\Ker}{Ker}

\newcolumntype{L}[1]{>{\raggedright\arraybackslash}p{#1}}
\newcolumntype{Y}{>{\raggedright\arraybackslash}X}
\setlist[itemize]{leftmargin=1.7em,itemsep=2pt,topsep=4pt}
\setlist[enumerate]{leftmargin=2em,itemsep=3pt,topsep=4pt}
\allowdisplaybreaks[2]

\definecolor{inkblue}{RGB}{40,73,100}
\definecolor{inkgreen}{RGB}{39,99,78}
\definecolor{inkorange}{RGB}{154,87,29}
\tikzset{
note/.style={draw=inkblue!65,rounded corners=2pt,fill=inkblue!4,align=center,inner sep=7pt,font=\small},
known/.style={draw=inkgreen!65,fill=inkgreen!6,align=center,inner sep=6pt,font=\small},
unknown/.style={draw=inkorange!75,fill=inkorange!7,align=center,inner sep=6pt,font=\small},
arr/.style={-{Stealth[length=2.1mm]},semithick,draw=inkblue}}

\date{}

\begin{document}
\pagestyle{plain}
\thispagestyle{plain}
\raggedbottom

\title[Ueda-type linearization of global complete intersections]
{Ueda-type linearization of global complete intersections in compact K\"ahler manifolds}
\author[Takayuki Koike and Masakazu Takakura]
{Takayuki KOIKE$^{1}$ and Masakazu Takakura$^{2}$}
\address{
$^{1}$ Division of Mathematics \\
Institute of Pure and Applied Sciences \\
University of \mbox{Tsukuba} \\
1-1-1 Tennodai, Tsukuba \\
Ibaraki 305-8571 \\
Japan
}
\email{tkoike@math.tsukuba.ac.jp}
\address{
$^{2}$ Department of Mathematical Sciences \\
Tokyo Metropolitan University \\
1-1 Minamiosawa, Hachioji-shi \\
Tokyo 192-0397, Japan
}
\email{takakura-masakazu@ed.tmu.ac.jp}

\begin{abstract}
Let $Y$ be a positive-dimensional smooth connected complete intersection cut out transversely
by global sections of a single line bundle $L$ on a compact K\"ahler manifold $X$.
Assuming that $L|_Y$ is unitary flat and that $(Y,X)$ is of infinite type,
we prove that $L$ is unitary flat on a neighborhood of $Y$.
The proof reduces the problem to the hypersurface case and establishes
an estimate for the constant terms of Laurent expansions that is uniform
in both the pole order and the flat coefficient line bundle.
As an application, we obtain semipositivity of the anticanonical bundle
of a blow-up of a del Pezzo manifold of degree one at a point.
\end{abstract}
\maketitle
\enlargethispage{3pt}

\section{Introduction}\label{sec:setting}

Ueda studied the analytic structure of neighborhoods of smooth compact curves
with unitary flat normal bundles in smooth complex surfaces \cite{U}.
In his classification, a pair is of \emph{infinite type} if the transition relations
between local defining functions can be made unitary linear to every finite order.
Otherwise, it is of \emph{finite type}, or of \emph{class $(\alpha)$}.
Among pairs of infinite type, those for which the line bundle associated
with the curve is unitary flat on a neighborhood are of \emph{class $(\beta)$};
the remaining pairs are of \emph{class $(\gamma)$}.
Little is known about neighborhoods of class $(\gamma)$.
To the authors' knowledge, the known examples are essentially based on
Ueda's suspension construction \cite[\S5, no.~4]{U} and its variants \cite{K1,KO}.
This raises the question of whether neighborhoods of class $(\gamma)$ can occur
in compact complex manifolds, particularly in compact K\"ahler manifolds.

For smooth compact submanifolds with unitary flat normal bundles,
Ueda classes and the notions of finite and infinite type are defined
in arbitrary dimension and codimension \cite[\S3]{K2}.
Ueda-type linearization theorems under torsion or Diophantine conditions
have also been extended to settings that include higher codimension
and singular curves \cite{K2,K3}.
Passing from the formal condition of infinite type to holomorphic
linearization requires estimates for the correction coefficients
that ensure convergence.

For a smooth hypersurface in a compact K\"ahler manifold with unitary flat,
non-torsion normal bundle, \cite[Theorem~4.4]{CLPT} implies that infinite type
gives unitary flatness of the associated divisor line bundle on a neighborhood if some positive power
of the unitary character of the normal bundle extends to the ambient manifold.
Recently, Chen--Filip--Sun--Tosatti--Zhang proved that no embedding
of a smooth elliptic curve in a compact complex surface is of class $(\gamma)$.
They also proved semipositivity of the anticanonical bundle of a surface
obtained by blowing up $\mathbb P^2$ at nine points on a smooth cubic curve
\mbox{\cite[Theorem~1.6, Corollary~1.2]{CFSTZ}}.
We prove the following result for complete intersections defined by
global sections of a single line bundle.

\begin{theorem}\label{main:linearization}
Let $X$ be a connected compact K\"ahler manifold, $L\to X$ a holomorphic
line bundle, and $r$ a positive integer. Suppose that global holomorphic sections
\[
s^1,s^2,\ldots,s^r\in H^0(X,L)
\]
have a common zero set
\[
Y=\{s^1=s^2=\cdots=s^r=0\}
\]
that is a positive-dimensional connected smooth submanifold, and that these
sections vanish transversely along $Y$.
If $L|_Y$ is unitary flat and $(Y,X)$ is of infinite type, then there is
a neighborhood $V\subset X$ of $Y$ on which $L|_V$ is unitary flat.
\end{theorem}

Transversality gives $\operatorname{codim}_X Y=r$ and
$N_{Y/X}\cong(L|_Y)^{\oplus r}$.
For $r=1$, applying the theorem to the line bundle $[Y]$ associated
with the divisor $Y$ and its canonical section gives the following.

\begin{corollary}\label{hyp:linearization}
Let $X$ be a connected compact K\"ahler manifold and $Y\subset X$
a positive-dimensional connected smooth closed hypersurface.
If $N_{Y/X}$ is unitary flat and $(Y,X)$ is of infinite type, then
$[Y]$ is unitary flat on a neighborhood of $Y$.
\end{corollary}
In particular, no embedding of a compact Riemann surface of any genus
in a compact K\"ahler surface is of class $(\gamma)$.

As a further application in arbitrary dimension, we obtain the following semipositivity result for
blow-ups of del Pezzo manifolds of degree one, which exist in every
dimension $n\ge2$ (see \S\ref{prelim:delpezzo}).
It can be viewed as a higher-dimensional analogue of the result
for blow-ups of $\mathbb P^2$ at nine points in
\cite[Corollary~1.2]{CFSTZ}.

\begin{corollary}\label{main:delpezzo}
Let $V_0$ be a smooth projective variety of dimension $n\ge2$ and
$F\to V_0$ an ample line bundle such that
\[
K_{V_0}^{-1}\cong F^{\otimes(n-1)},\qquad
\int_{V_0}c_1(F)^{\wedge n}=1,
\]
where $c_1(F)$ denotes the first Chern class of $F$.
Let $C$ be the smooth transverse intersection of $n-1$ general members
of $|F|$. For every $q\in C$, the anticanonical bundle $K_X^{-1}$ of
$X=\operatorname{Bl}_qV_0$ is semipositive; that is, it admits a
$C^\infty$ Hermitian metric $h$ whose Chern curvature form is
positive semidefinite at every point.
\end{corollary}

Section~\ref{sec:prelim} collects the preliminaries.
In Section~\ref{sec:ci-proof}, we reduce Theorem~\ref{main:linearization}
to the hypersurface case, Corollary~\ref{hyp:linearization}.
Section~\ref{sec:main-proof} proves this corollary following Ueda's method \cite{U}.
As explained in \S\ref{sec:outline}, the proof reduces to a uniform $L^\infty$ estimate
for solutions of the \v{C}ech equations arising from Laurent principal parts.
This estimate is stated in Proposition~\ref{res:uniform} and proved in \S\ref{res:proof};
the proofs of the main results are completed in \S\ref{sec:hyp-proof}.
Section~\ref{sec:delpezzo} gives the semipositivity applications and proves Corollary~\ref{main:delpezzo}.

For an $n$-dimensional complex manifold $X$ and a closed complex
submanifold $Y\subset X$, we use the following notation and conventions:
\begin{itemize}
\item $\mathcal O_X$ denotes the structure sheaf of $X$, and
$\mathcal I_Y\subset\mathcal O_X$ the ideal sheaf of $Y$.
For a divisor $D$, $[D]$ denotes the associated line bundle and
$\mathcal O_X(D)$ its sheaf of holomorphic sections.
We write $N_{Y/X}:=T_X|_Y/T_Y$ for the normal bundle of $Y$ in $X$.
\item For a holomorphic vector bundle $E\to X$, we write
$H^q(X,E)$ for $H^q(X,\mathcal O_X(E))$.
The trivial holomorphic line bundle on $X$ is denoted by $\mathbb I_X$.
We also write $E^m$ for the tensor power $E^{\otimes m}$ of a line bundle,
using the dual bundle for negative powers.
For a holomorphic line bundle $E\to X$, $|E|$ denotes its complete linear system.
\item $K_X$ denotes the canonical bundle of $X$, and $\Omega_X^p$
the sheaf of holomorphic $p$-forms. In particular,
$\mathcal O_X(K_X)\cong\Omega_X^n$.
\item A holomorphic line bundle is called \emph{unitary flat} if it admits
holomorphic local frames whose transition functions are locally constant
with values in $\mathrm U(1)=\{t\in\mathbb C\mid |t|=1\}$.
We denote the flat connection of a unitary flat line bundle $E$ by
$\nabla_E$, and use the same notation for its extension to the exterior
covariant derivative on $E$-valued forms.
A holomorphic line bundle $E$ is called \emph{torsion} if
$E^m\cong\mathbb I_X$ for some positive integer $m$, and
\emph{non-torsion} otherwise.
\item Let $E\to Y$ be a unitary flat line bundle on a closed complex
submanifold $Y$ of a complex manifold $X$.
Its fixed unitary flat structure extends to a sufficiently small
tubular neighborhood $V$ of $Y$, uniquely up to flat isomorphism.
Indeed, the inclusion $Y\hookrightarrow V$ is a homotopy equivalence,
and unitary flat structures are described by representations of
the fundamental group in $\mathrm U(1)$ (see \cite[\S2.1]{K2}).
We call this the \emph{flat extension} of $E$ and denote it by
$\widetilde E\to V$.
\item $\operatorname{Pic}^0(X)$ denotes the group of isomorphism classes
of topologically trivial holomorphic line bundles on $X$.
\item $U\Subset V$ means that the closure $\overline U$ is a compact
subset of $V$, or equivalently that $U$ is relatively compact in $V$.
\item $[\xi^m]A(\xi)$ denotes the coefficient of $\xi^m$ in a formal
power series $A(\xi)$.
For finite-dimensional vectors, we use the maximum of the absolute
values of the components as the norm.
\end{itemize}

\vskip3mm
\noindent\textbf{Acknowledgment. }
The first author is supported by the Grant-in-Aid for Scientific Research C (23K03119) from JSPS.
The second author is supported by JST SPRING, Japan Grant Number JPMJSP2156.

\vskip3mm
\noindent\textbf{AI usage statement. }
The authors formulated the research problem and determined the mathematical
context of the main results. At an early stage of the investigation,
generative AI (Astra 6.3) proposed a preliminary version of the core argument.
This draft lacked a coherent organization, was far from being readable,
and differed substantially from the proof presented here.
Through discussions between the authors, also with AI assistance,
the authors identified the uniform estimate for Laurent principal parts
(Proposition~\ref{res:uniform}) as the core of the proof and recognized
that the remaining parts of the proof of Corollary~\ref{hyp:linearization}
could largely be organized along the lines of \cite{U}.
They then reconstructed the proof.
The generalization from Corollary~\ref{hyp:linearization} to
Theorem~\ref{main:linearization} and its applications were conceived by the authors.
For the organization and presentation of the proof in \S\ref{sec:ci-proof},
AI proposed a simplification of the concrete proof strategy initially
provided by the authors; the authors examined and revised this proposal
to obtain the present argument.
The authors have verified the mathematical content of this paper
and take full responsibility for it.

\section{Preliminaries}\label{sec:prelim}

\subsection{Blowing up a del Pezzo manifold of degree one at a point}\label{prelim:delpezzo}\label{dp:geometry}

We recall the setting of \cite[\S6.3]{K2}.
Let $V_0$ be a smooth projective manifold of dimension $n\ge2$ and
$F\to V_0$ an ample line bundle such that
\[
 K_{V_0}^{-1}\cong F^{n-1},\qquad \int_{V_0}c_1(F)^{\wedge n}=1.
\]
Such a pair $(V_0,F)$ is called a del Pezzo manifold of degree one.
These manifolds exist for every integer $n\ge2$
\cite[(16.5)--(16.7)]{F}.
For the classification in higher dimensions, see also \cite[Theorem~1.2(i)]{KP}.
Put $r=n-1$ and choose general members $D_\lambda\in|F|$ $(1\le\lambda\le r)$ so that
\[
 V_n=V_0,\qquad V_k=\bigcap_{\lambda=1}^{n-k}D_\lambda\quad(1\le k<n)
\]
are smooth and connected, and the intersections are transverse.
Writing $F_k=F|_{V_k}$, the adjunction formula gives
\[
 K_{V_k}^{-1}\cong F_k^{k-1},\qquad \int_{V_k}c_1(F_k)^{\wedge k}=1.
\]
In particular, $C:=V_1$ is a smooth elliptic curve with $\deg(F|_C)=1$.

Choose $q\in C$, and let
$\pi\colon X=\operatorname{Bl}_qV_0\to V_0$ be the blow-up at $q$, with exceptional divisor $E$.
Let $Y$ be the strict transform of $C$, and put
\[
 L:=\pi^*F\otimes[-E].
\]
Under the identification $Y\cong C$, the line bundle
$L|_Y\cong F|_C\otimes[-q]$ has degree $0$ and is therefore unitary flat.
The strict transforms $\widetilde D_\lambda\in|L|$ of $D_\lambda$ intersect transversely,
and their intersection is exactly $Y$ \cite[\S6.3]{K2}.
Their defining sections $s^\lambda\in H^0(X,L)$ therefore satisfy
the geometric hypotheses of Theorem~\ref{main:linearization}.
The normal and anticanonical bundles are given by
\begin{equation}\label{dp:normal-canonical}
 N_{Y/X}\cong(L|_Y)^{\oplus r},\qquad K_X^{-1}\cong L^r.
\end{equation}

\begin{example}
 Let $n=2$, and let $V_0$ be the del Pezzo surface of degree one obtained
 by blowing up $\mathbb P^2$ at eight points in general position.
 Then $F=K_{V_0}^{-1}$, and the curve $C$ above is a smooth anticanonical curve.
 If $q\in C$ lies outside the eight exceptional curves of $V_0$,
 then $X$ is the blow-up of $\mathbb P^2$ at nine distinct points, and $L=K_X^{-1}$.
 This is the surface case of the preceding construction
 \cite[the remark after Corollary~1.3]{K2}.
\end{example}

\subsection{Local description of unitary flat line bundles}\label{app:flat}

We express the holomorphic structure of a unitary flat line bundle close to
the trivial bundle by an operator on the trivial smooth line bundle.

\begin{lemma}\label{app:flat-deformation}
Let $Y$ be a connected compact K\"ahler manifold, and fix a K\"ahler metric on $Y$.
For a unitary flat line bundle $E$ sufficiently close to the trivial bundle
$\mathbb I_Y$ in $\operatorname{Pic}^0(Y)$, one can choose a global smooth unit frame,
depending on $E$, in which
\begin{equation}\label{app:perturbed-dbar}
 \bar\partial_E=\bar\partial+\bar\eta\wedge,
 \qquad \nabla_E=d+(\bar\eta-\eta)\wedge,
 \qquad \eta\in H^0(Y,\Omega_Y^1).
\end{equation}
Here $\nabla_E$ is the Chern connection of the flat metric.
After fixing a sufficiently small neighborhood of the origin in $H^0(Y,\Omega_Y^1)$,
one can choose $\eta$ uniquely in that neighborhood.
Moreover, let $\{E_n\}_{n\in\mathbb Z_{\ge0}}$ be a sequence in $\operatorname{Pic}^0(Y)$
such that $E_n\to\mathbb I_Y$ as $n\to\infty$ in its natural topology as a complex Lie group.
For all sufficiently large $n$, choose $\eta_n$ as in \eqref{app:perturbed-dbar}. Then
\[
 \|\eta_n\|_{L^2(Y)}\longrightarrow0\qquad\text{as }n\to\infty.
\]
The $L^2$ norm is taken with respect to the fixed K\"ahler metric.
For all sufficiently large $n$, we also have $E_n\not\cong\mathbb I_Y$ if and only if $\eta_n\ne0$.
\end{lemma}

\begin{proof}
The Albanese map $\operatorname{alb}_Y:Y\to\operatorname{Alb}(Y)$ induces
isomorphisms
\[
 \begin{aligned}
 \operatorname{Pic}^0(\operatorname{Alb}(Y))&\cong\operatorname{Pic}^0(Y),\\
 H^0(\operatorname{Alb}(Y),\Omega_{\operatorname{Alb}(Y)}^1)&\cong H^0(Y,\Omega_Y^1)
 \end{aligned}
\]
by pullback. Pulling back the unit frame and the expression for the
$\bar\partial$ operator on the complex torus via $\operatorname{alb}_Y$ gives the assertion,
with $\eta$ the corresponding element of $H^0(Y,\Omega_Y^1)$.
For details, see
\cite[Lemma~2.11, \mbox{Propositions}~2.13, 2.27, 2.30]{HK}.
\end{proof}

\subsection{Local coordinates and norms}\label{sec:local-data}\label{res:setting}

Let $X$ be a connected compact K\"ahler manifold, $L\to X$ a holomorphic line bundle,
and $Y$ a connected smooth submanifold of positive dimension given by the transverse
common zero set of $s^1,s^2,\ldots,s^r\in H^0(X,L)$.
Assume that $L|_Y$ is unitary flat, and put $d=\dim_{\mathbb C}Y$.
In this subsection we fix the cover and coordinates without assuming infinite type.

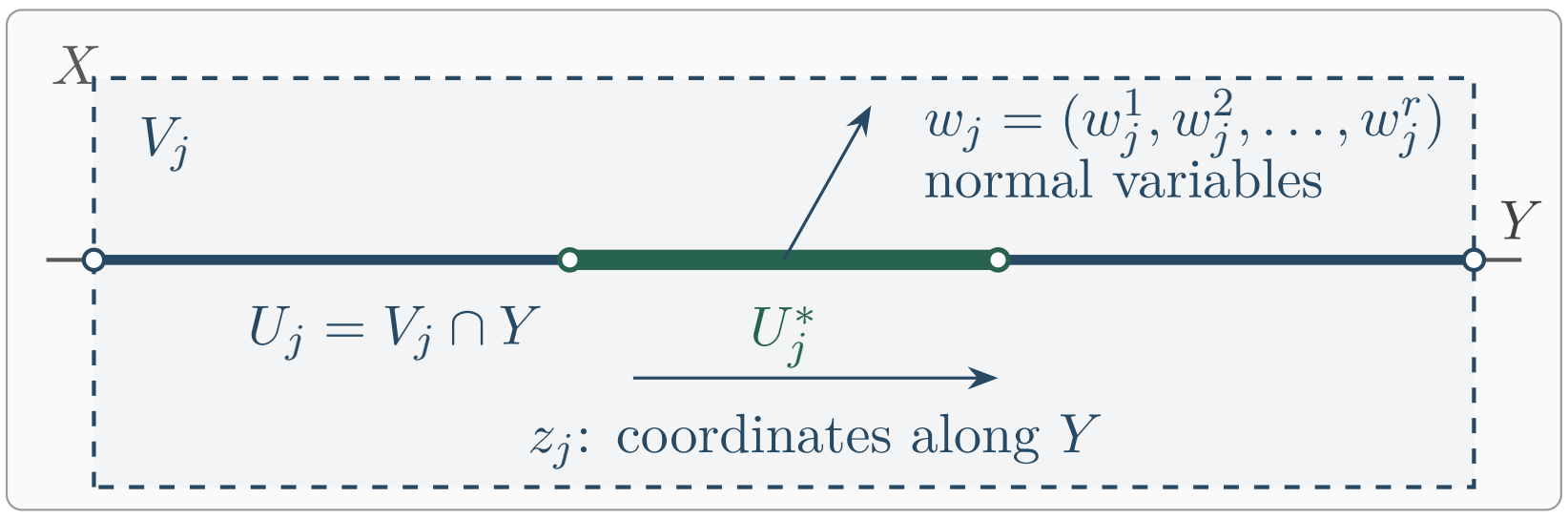
\begin{figure}[htbp]
\centering
\begin{tikzpicture}[x=1.1cm,y=1.05cm,font=\small]
 \fill[black!2,rounded corners=3pt] (-4.9,-1.65) rectangle (4.9,1.65);
 \draw[black!40,rounded corners=3pt] (-4.9,-1.65) rectangle (4.9,1.65);
 \node[anchor=north west,text=black!65] at (-4.75,1.55) {$X$};
 \fill[inkblue!6] (-4.35,-1.5) rectangle (4.35,1.2);
 \draw[inkblue,thick,dashed] (-4.35,-1.5) rectangle (4.35,1.2);
 \node[anchor=north west,text=inkblue] at (-4.2,1.08) {$V_j$};

 \draw[black!65,thick] (-4.65,0)--(4.65,0);
 \node[above,text=black!75] at (4.65,0) {$Y$};
 \draw[inkblue,line width=2pt] (-4.35,0)--(4.35,0);
 \draw[inkgreen,line width=4pt] (-1.35,0)--(1.35,0);
 \foreach \x in {-4.35,4.35}
   \draw[inkblue,fill=white,line width=.8pt] (\x,0) circle (2pt);
 \foreach \x in {-1.35,1.35}
   \draw[inkgreen,fill=white,line width=1pt] (\x,0) circle (2pt);
 \node[below=5pt,text=inkblue] at (-2.45,0) {$U_j=V_j\cap Y$};
 \node[below=5pt,text=inkgreen] at (0,0) {$U_j^*$};

 \draw[arr] (-.95,-.78)--(1.35,-.78);
 \node[below=3pt,text=inkblue] at (.2,-.78) {$z_j$: coordinates along $Y$};
 \draw[arr] (0,0)--(.55,1.02);
 \node[anchor=west,text=inkblue] at (.75,.9)
   {$w_j=(w_j^1,w_j^2,\ldots,w_j^r)$};
 \node[anchor=west,text=inkblue] at (.75,.54) {normal variables};
\end{tikzpicture}
\caption{Local coordinates and the open covers.}
\label{fig:local-coordinate-cover}
\end{figure}

Choose a finite family $\{(V_j,(z_j,w_j))\}_{j\in J}$ of holomorphic coordinate
neighborhoods in $X$ covering $Y$, and put
\[
 V=\bigcup_{j\in J}V_j,\quad
 \mathcal V=\{V_j\}_{j\in J},\quad
 U_j=V_j\cap Y,\quad \mathcal U=\{U_j\}_{j\in J}.
\]
Here $z_j=(z_j^1,z_j^2,\ldots,z_j^d)$ gives the coordinates along $Y$,
and $w_j=(w_j^1,w_j^2,\ldots,w_j^r)$ consists of the functions representing
$s^1,s^2,\ldots,s^r$ in a common local frame.
Transversality allows us to use these functions as normal coordinates.
Take each $U_j$ to be a coordinate ball, with coordinates defined on a neighborhood of $\overline{U_j}$.
Choose also an inner open cover
\[
 \mathcal U^*=\{U_j^*\}_{j\in J},\qquad
 U_j^*\Subset U_j,\qquad Y=\bigcup_{j\in J}U_j^*.
\]
Take $V$ inside a tubular neighborhood that deformation retracts onto $Y$.
Figure~\ref{fig:local-coordinate-cover} shows the relation between these coordinates and covers.

\FloatBarrier

After matching the frames to first order with flat frames of $L|_Y$,
we can write
\begin{equation}\label{eq:common-transition}
 z_k=z_k(z_j,w_j),\qquad
 t_{jk}w_k=(1+a_{jk}(z_j,w_j))w_j,\qquad a_{jk}(z_j,0)=0
\end{equation}
for locally constant $t_{jk}\in\mathrm U(1)$ and holomorphic functions $a_{jk}$.
On overlaps, we use the usual identification obtained by substituting the coordinate changes,
writing $z_k(z_j,w_j)$ explicitly when necessary.
The locally constant factors are chosen separately on each connected component of an overlap.
Here $1+a_{jk}$ is the common ratio of $t_{jk}w_k^\lambda$ to $w_j^\lambda$,
independent of $\lambda\in\{1,2,\ldots,r\}$.
Indeed, for each $\lambda$, the functions $w_j^\lambda$ and $w_k^\lambda$ represent
the same global section $s^\lambda$ in two fixed local frames, so their ratio is
a transition function of $L$. Thus
$t_{jk}w_k^\lambda/w_j^\lambda=1+a_{jk}$ is independent of $\lambda$.

If $L|_V$ is unitary flat, then, after shrinking the neighborhood, we can take
the local components $u_j^\lambda$ of $s^\lambda$ in its flat frames so that
\[
 u_j=(u_j^1,u_j^2,\ldots,u_j^r),\qquad
 t_{jk}u_k=u_j,\qquad du_j|_{U_j}=dw_j|_{U_j}.
\]
Conversely, if $w_j$ and $u_j$ differ by a common nowhere-vanishing holomorphic scalar
and satisfy this transition relation, their ratio gives flat frames of $L$.

Since the proof of the main theorem reduces to the hypersurface case,
the proof of Corollary~\ref{hyp:linearization} is the analytic core of this paper.
For the rest of this subsection, take $r=1$, so that
$L=[Y]$ and $L|_Y=N_{Y/X}$. The normal coordinate $w_j$ is then a single variable, and
\[
 t_{jk}w_k=w_j+O(w_j^2).
\]

Identify $U_j$ with its image under the $z_j$ coordinates, and for a common $\rho_*>0$ take
\[
 V_j=\{(z_j,w_j)\mid z_j\in U_j,\ |w_j|<\rho_*\},\qquad
 U_j=V_j\cap Y.
\]
Extend the coordinates to a neighborhood of $\overline{U_j}\times\{|w_j|\le\rho_*\}$.
Take $dw_j|_Y$ to be a flat unit frame of the conormal bundle,
normalized so that $t_{jk}w_k=w_j+O(w_j^2)$.

\begin{figure}[htbp]
\centering
\begin{tikzpicture}[x=1.1cm,y=1cm,font=\small]
 \fill[black!2,rounded corners=3pt] (-4.2,-1.8) rectangle (4.2,1.8);
 \draw[black!45,rounded corners=3pt] (-4.2,-1.8) rectangle (4.2,1.8);
 \node[anchor=south west,text=black!65] at (-4.7,1.8) {coordinate extension domain};
 \fill[inkblue!7] (-3.5,-1.35) rectangle (3.5,1.35);
 \draw[inkblue,thick,dashed] (-3.5,-1.35) rectangle (3.5,1.35);
 \draw[inkgreen,thick,dashed] (-3.5,.7)--(3.5,.7);
 \draw[inkgreen,thick,dashed] (-3.5,-.7)--(3.5,-.7);
 \draw[->,black!55] (0,-2.05)--(0,2.3) node[above] {$w_j$};
 \draw[->,thick] (-4.6,0)--(4.65,0) node[right] {$z_j$};
 \draw[inkblue,line width=1.5pt] (-3.5,0)--(3.5,0);
 \node[below,text=inkblue] at (-2.5,0) {$U_j$};
 \node[below] at (4,0) {$Y$};
 \node[anchor=north west,text=inkblue] at (-3.4,1.3) {$V_j$};
 \draw[inkblue,line width=1pt,|-|] (0,0)--(0,1.35)
    node[pos=.78,right=3pt] {$\rho_*$};
 \draw[inkgreen,line width=1pt,|-|] (1.8,0)--(1.8,.7)
    node[midway,right=3pt] {$\rho$};
 \node[text=inkgreen] at (2.4,-2.05) {$0<\rho<\rho_*$};
\end{tikzpicture}
\caption{Local coordinates and radii for the estimates.}
\label{fig:local-radii}
\end{figure}
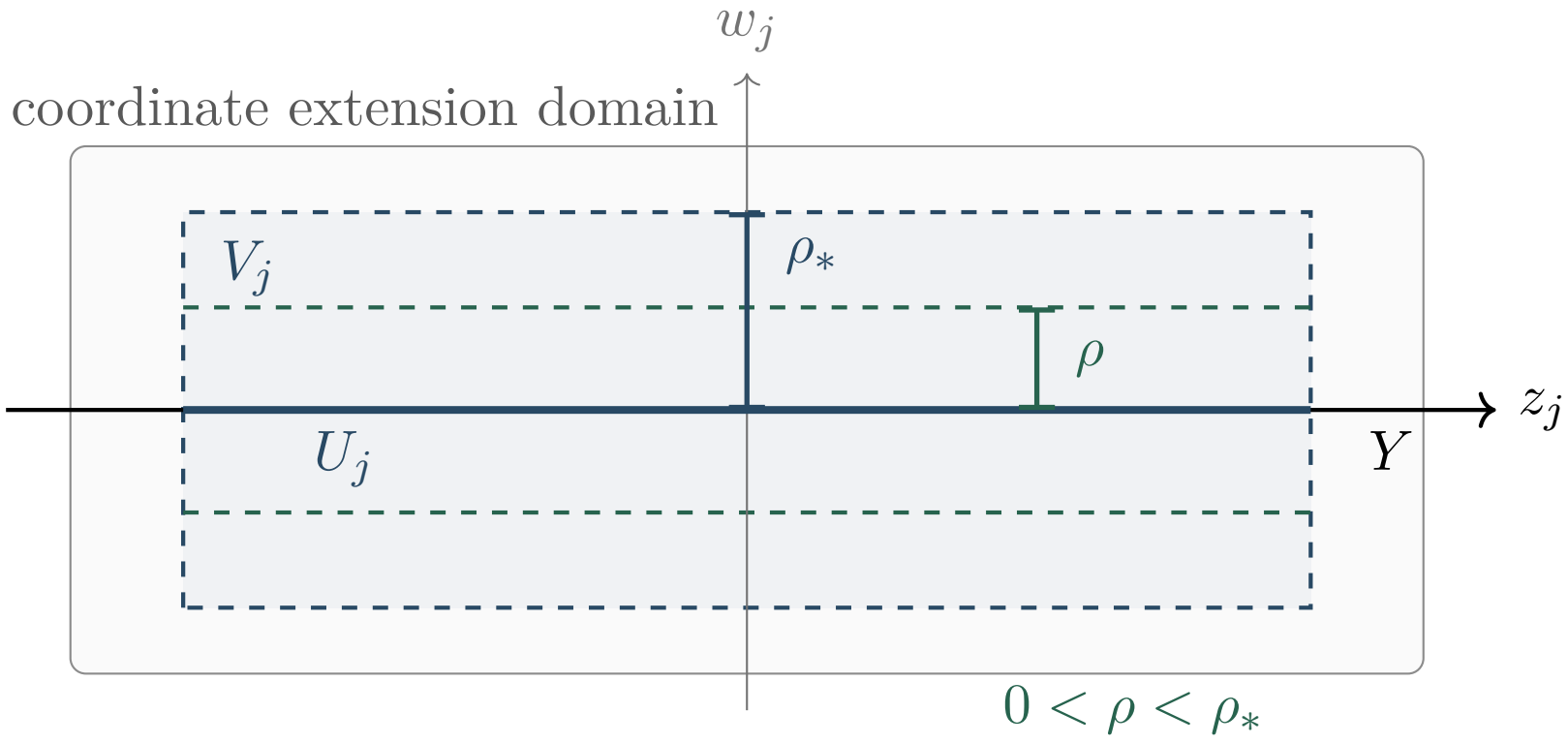

Choose common constants $R,c>0$ such that, for all $j,k$ and $p\in U_j\cap U_k^*$,
\[
 \begin{gathered}
 \{z_j=z_j(p),\ |w_j|\le R\}\subset V_j\cap V_k,\\
 z_k(z_j(p),w_j)\in U_k,\qquad
 |w_k(z_j(p),w_j)|\ge c|w_j|\quad (|w_j|\le R).
 \end{gathered}
\]
This is possible by $\overline{U_k^*}\Subset U_k$, the extension domains of the coordinates,
and the uniformity of $t_{jk}w_k/w_j=1+O(w_j)$.
For example, we can take $c=1/2$ for sufficiently small $R<\rho_*$.
Fix also
\[
 0<\rho_0<\min(R,cR).
\]
Here $R$ is the radius of the discs contained in the overlaps.
In what follows, $0<\rho\le\rho_0$ is the radius at which the estimates are taken.

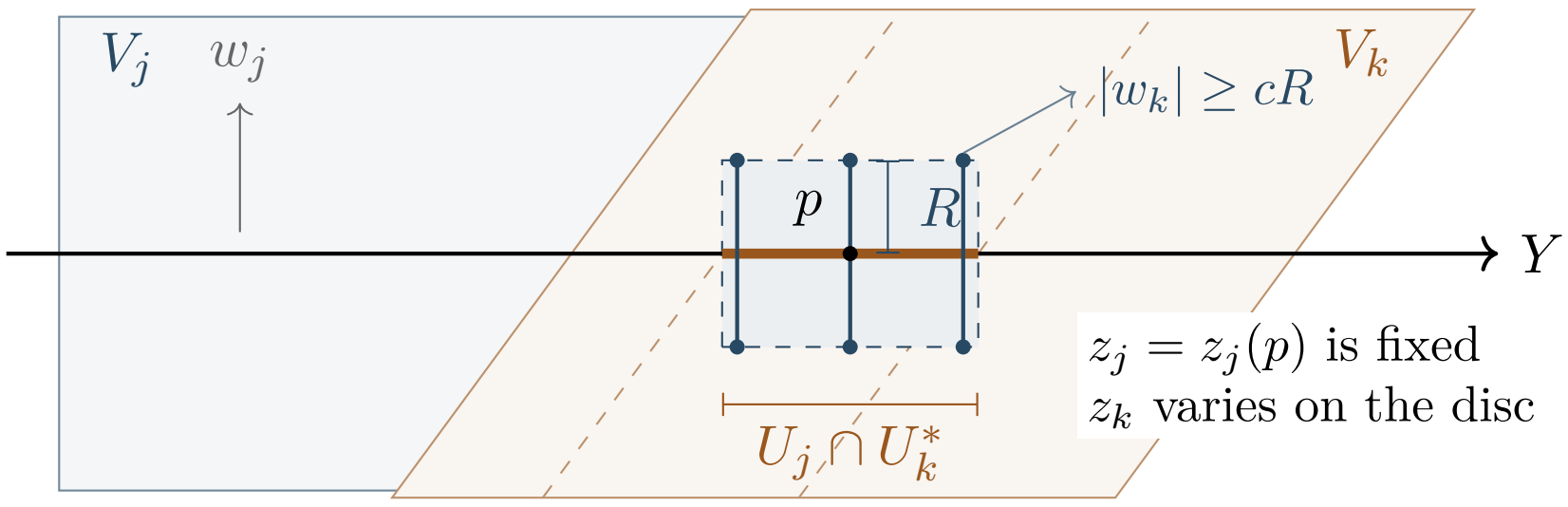
\begin{figure}[htbp]
\centering
\begin{tikzpicture}[x=1.05cm,y=1cm,font=\small]
 \fill[inkblue!5] (-4.1,-1.65) rectangle (2.35,1.65);
 \draw[inkblue!65] (-4.1,-1.65) rectangle (2.35,1.65);
 \fill[inkorange!6] (-1.89,-1.7)--(2.91,-1.7)--(5.29,1.7)--(.49,1.7)--cycle;
 \draw[inkorange!65] (-1.89,-1.7)--(2.91,-1.7)--(5.29,1.7)--(.49,1.7)--cycle;
 \draw[inkorange!65,dashed] (-.89,-1.7)--(1.49,1.7);
 \draw[inkorange!65,dashed] (.81,-1.7)--(3.19,1.7);
 \fill[inkblue!9] (.3,-.65) rectangle (2,.65);
 \draw[inkblue,dashed] (.3,-.65) rectangle (2,.65);
 \node[text=inkblue] at (-3.65,1.35) {$V_j$};
 \node[text=inkorange] at (4.55,1.4) {$V_k$};
 \draw[->,thick] (-4.45,0)--(5.45,0) node[right] {$Y$};
 \draw[inkorange,line width=2pt] (.3,0)--(2,0);
 \foreach \x in {.4,1.15,1.9} {
  \draw[inkblue,thick] (\x,-.65)--(\x,.65);
  \fill[inkblue] (\x,.65) circle (1.5pt);
  \fill[inkblue] (\x,-.65) circle (1.5pt);
 }
 \fill (1.15,0) circle (1.5pt);
 \node[above left=2pt] at (1.15,0) {$p$};
 \draw[inkblue,|-|] (1.4,0)--(1.4,.65) node[midway,right=2pt] {$R$};
 \draw[->,black!60] (-2.9,.15)--(-2.9,1.05) node[above] {$w_j$};
 \draw[inkorange,|-|] (.3,-1.05)--(2,-1.05);
 \node[below,text=inkorange] at (1.15,-1.05) {$U_j\cap U_k^*$};
 \node[align=left,anchor=west,font=\footnotesize,fill=white,inner sep=2pt] at (2.65,-.85)
   {$z_j=z_j(p)$ is fixed\\$z_k$ varies on the disc};
 \draw[->,inkblue!70] (1.9,.7)--(2.65,1.13);
 \node[anchor=west,text=inkblue,font=\footnotesize] at (2.65,1.13) {$|w_k|\ge cR$};
\end{tikzpicture}
\caption{The overlap $V_j\cap V_k$ and its surroundings.}
\label{fig:overlap-discs}
\end{figure}

Let $E\to Y$ be a unitary flat line bundle, and let $\widetilde E\to V$
denote the restriction to $V$ of its flat extension.
Choose a parallel unit frame $\epsilon_j$ of $\widetilde E$ on $V_j$, and write
$\epsilon_k=\tau_{jk}\epsilon_j$, $|\tau_{jk}|=1$.
We do not assume that $E$ admits a flat extension to all of $X$.
For local sections $h_j\epsilon_j|_{U_j}$ of $E$, write
$h=\{(U_j,h_j)\}_{j\in J}$ for the family of their coefficients, and set
\[
 \|h\|_{\mathcal U}=\max_j\sup_{U_j}|h_j|,\qquad
 \|h\|_{\mathcal U^*}=\max_j\sup_{U_j^*}|h_j|.
\]
The latter is the norm of the family obtained by restricting $h$ to the inner cover.
Since the frames are unitary and flat, the absolute value of each coefficient
equals the norm of its section in the flat metric.

We will often consider meromorphic functions on $V_j$ whose poles lie only along $Y$.
We call the negative-power part of the Laurent expansion of such a function
in the normal variable $w_j$ its Laurent principal part.
For some integer $\nu\ge1$ and
$p_{j,\ell}\in\mathcal O_Y(U_j)$ $(1\le\ell\le\nu)$, it has the form
\[
 P_j(z_j,w_j)=\sum_{\ell=1}^{\nu}p_{j,\ell}(z_j)w_j^{-\ell}.
\]
Extend the coefficients to $V_j$ as functions of $z_j$ alone, and write
$P=\{(V_j,P_j)\}_{j\in J}$ for the resulting family.
We use the same terminology for meromorphic sections by considering their function
representations in local frames.
Put $S_\rho^1:=\{w\in\mathbb C\mid |w|=\rho\}$, and let
$\mathcal U\times S_\rho^1$ denote the family of circles
$\{U_j\times S_\rho^1\}_{j\in J}$ written in the respective local coordinates.
Define the supremum norm on this family by
\[
 \|P\|_{\mathcal U\times S_{\rho}^1}:=\max_{j\in J}\sup_{\substack{z_j\in U_j\\ |w_j|=\rho}}
 |P_j(z_j,w_j)|\qquad(0<\rho\le\rho_0).
\]
\FloatBarrier

\subsection{Ueda type and formal corrections}\label{sec:formal-prelim}\label{ci:formal}

For a smooth submanifold with unitary flat normal bundle, Ueda classes and the notions
of finite and infinite type are defined in arbitrary dimension and codimension
\cite[\S3]{K2}. We recall the form needed in the setting of \S\ref{sec:local-data}.
For $m\ge1$, a system $\{(V_j,u_j)\}_{j\in J}$ of holomorphic defining functions with fixed
first-order frames is said to be of type $m$ if
\[
 du_j|_{U_j}=dw_j|_{U_j},\qquad
 t_{jk}u_k-u_j\in(\mathcal I_Y^{m+1})^{\oplus r}.
\]
Thus the system glues linearly through degree $m$ in the normal variables.

\begin{definition}\label{def:infinite-type}
 We say that $(Y,X)$ is of \emph{infinite type} if a holomorphic system of defining
 functions of type $m$ exists for every $m\ge1$.
 It is of \emph{finite type} if the largest integer $m$ for which a system of type $m$ exists is finite.
 The neighborhoods on which the systems are defined may depend on $m$.
\end{definition}

Under the hypotheses of Theorem~\ref{main:linearization}, first consider the case where $L|_Y$ is torsion.
For $r=1$, the conclusion follows from \cite[Theorem~1.1(i)]{K2}.
For $r\ge2$, the equation $s^1=0$ defines a smooth hypersurface $S$ near $Y$,
and $N_{Y/S}\cong(L|_Y)^{\oplus(r-1)}$ is unitary flat.
Hence \cite[Theorem~1.1(ii)]{K2} shows that $[S]$, and thus $L$, is unitary flat
on a neighborhood of $Y$.
The case that remains to be proved here is therefore the one where $L|_Y$ is non-torsion.

For this paragraph, take $r=1$ and let $\{(V_j,w_j)\}_{j\in J}$
be a system of type $\mu$, where $\mu\ge1$.
Writing
\[
 t_{jk}w_k=w_j+f_{jk,\mu+1}(z_j)w_j^{\mu+1}+O(w_j^{\mu+2}),
\]
we have
\[
 \frac1{(t_{jk}w_k)^\mu}-\frac1{w_j^\mu}
 =-\mu f_{jk,\mu+1}+O(w_j).
\]
The \v{C}ech cocycle with components
$f_{jk,\mu+1}(dw_j|_Y)^{\otimes\mu}$ on $U_j\cap U_k$
represents the $\mu$th Ueda class in $H^1(Y,N_{Y/X}^{-\mu})$
\cite[\S2, nos.~1--2]{U}
(see also \cite[\S3]{K2} and \cite[\S3.1]{K3}).
Writing this single correction step as $w_j=u_j+F_{j,\mu+1}(z_j)u_j^{\mu+1}$,
the correction equation is
\[
 t_{jk}^{-\mu}F_{k,\mu+1}-F_{j,\mu+1}=f_{jk,\mu+1}.
\]
In this paragraph, $F_{j,\mu+1}$ denotes the correction coefficient used in this single step.
Then
\[
 \frac1{\mu u_j^\mu}
 =\frac1{\mu w_j^\mu}+F_{j,\mu+1}+O(w_j).
\]
Thus the correction coefficient glues the inverse powers through the constant term,
in addition to their principal parts.

Return to arbitrary codimension $r$, and fix the initial coordinates of \S\ref{sec:local-data}.
Following Ueda's formal construction \cite[\S4, no.~2]{U} and its extension
to higher codimension in \cite[\S4.1, \S4.4]{K2}, we write the inverse transformation
from the fixed initial coordinates as
\begin{equation}\label{ci:inverse-additive}
 \begin{aligned}
 w_j&=u_j+\sum_{\mu\ge2}F_{j,\mu}(z_j;u_j),\\
 F_{j,\mu}(z_j;\xi)
 &=\sum_{|\alpha|=\mu}F_{j,\alpha}(z_j)\xi^\alpha.
 \end{aligned}
\end{equation}
Here $\xi=(\xi^1,\xi^2,\ldots,\xi^r)$ is the normal variable, and for
$\alpha=(\alpha_1,\alpha_2,\ldots,\alpha_r)\in\mathbb Z_{\ge0}^r$ we put
$|\alpha|=\sum_{a=1}^r\alpha_a$ and
$\xi^\alpha=\prod_{a=1}^r(\xi^a)^{\alpha_a}$.
The coefficient $F_{j,\alpha}$ is a $\mathbb C^r$-valued holomorphic function on $U_j$,
and $F_{j,\mu}$ is a vector-valued homogeneous polynomial of degree $\mu$ in $\xi$.
Extend each coefficient to $V_j$ as a function depending only on the initial coordinate $z_j$.
For vectors, we use the maximum of the absolute values of their components as the norm.

\Needspace{10\baselineskip}
\begin{lemma}\label{hyp:formal}
 In the setting of Theorem~\ref{main:linearization}, suppose that $(Y,X)$ is of infinite type
 and $L|_Y$ is non-torsion. For the fixed cover and initial coordinates,
 there exist unique coefficients $F_{j,\mu}$ such that the formal system of defining functions
 obtained from \eqref{ci:inverse-additive} satisfies $t_{jk}u_k=u_j$.
 Each coefficient can also be taken to be holomorphic on a neighborhood of $\overline{U_j}$.
 For each $m\ge0$, let $u_j^{[m]}$ be the local inverse obtained by solving for $\xi$
 the relation
 \[
 w_j=\xi+\sum_{\mu=2}^{m+1}F_{j,\mu}(z_j;\xi),
 \]
 obtained by truncating \eqref{ci:inverse-additive} at degree $m+1$.
 Then $u_j^{[m]}$ is holomorphic on some neighborhood $U_j\subset V_j^{[m]}\subset V_j$,
 and the system of defining functions $\{(V_j^{[m]},u_j^{[m]})\}_{j\in J}$ satisfies
 \begin{equation}\label{ci:finite-flatness}
 t_{jk}u_k^{[m]}-u_j^{[m]}\in(\mathcal I_Y^{m+2})^{\oplus r}.
 \end{equation}
 For the empty sum, set $u_j^{[0]}=w_j$.
\end{lemma}
\begin{proof}
 For the inductive construction of the formal coefficients and the properties of finite jets, see
 \cite[\S4.4, Claim~4.3, Lemma~4.4(a),(b)]{K2} and
 \cite[\S3.2, Lemma~3.5]{K3}.
 We first carry out the construction on a slightly larger cover and then restrict.
 The coefficient bundle in the correction equation of degree $\mu\ge2$ is a direct sum
 of copies of the nontrivial unitary flat line bundle $(L|_Y)^{1-\mu}$,
 and therefore has no nonzero global holomorphic sections \cite[Lemma~2.1]{K2}.
 Thus the solution of the \v{C}ech equation at each step is unique,
 and hence so is the formal correction.
\end{proof}

Assume now that $r=1$.
Then $L=[Y]$ and $L|_Y=N_{Y/X}$. Writing the homogeneous polynomials as
$F_{j,\mu}(z_j;\xi)=F_{j,\mu}(z_j)\xi^\mu$, we have
\begin{equation}\label{eq:inverse-additive}
 w_j=u_j+\sum_{\mu\ge2}F_{j,\mu}(z_j)u_j^\mu,
 \qquad F_{j,\mu}\in\mathcal O_Y(U_j).
\end{equation}
The inverse at finite order is determined by
\begin{equation}\label{hyp:finite-inverse}
 w_j=u_j^{[m]}+\sum_{\mu=2}^{m+1}
       F_{j,\mu}(z_j)(u_j^{[m]})^\mu,
\end{equation}
and \eqref{ci:finite-flatness} becomes
\begin{equation}\label{hyp:finite-flatness}
 t_{jk}u_k^{[m]}-u_j^{[m]}=O(w_j^{m+2}).
\end{equation}
Thus the $u_j^{[m]}$ form a system of type $m+1$.

If $N_{Y/X}$ is non-torsion and $(Y,X)$ is of infinite type, Lemma~\ref{hyp:formal}
uniquely determines all the coefficients in \eqref{eq:inverse-additive}.
It remains to estimate them on the same cover and show that the series has a positive radius of convergence.

Finally, return to arbitrary codimension $r$.
For a complete intersection defined by sections of a single line bundle,
all components of the transition equation \eqref{eq:common-transition} have the same factor.
To preserve this structure in the correction, we seek a form that multiplies
each component by the same factor.
More precisely, let $F_{j,\mu}^\lambda$ denote the $\lambda$th component of $F_{j,\mu}$.
Using holomorphic functions $p_{j,\alpha}\in\mathcal O_Y(U_j)$, we seek a representation
\begin{equation}\label{ci:common-factor}
 \begin{gathered}
 p_{j,\mu-1}(z_j;\xi)
 :=\sum_{|\alpha|=\mu-1}p_{j,\alpha}(z_j)\xi^\alpha,\\[3pt]
 \begin{pmatrix}
 F_{j,\mu}^1(z_j;\xi)\\
 F_{j,\mu}^2(z_j;\xi)\\
 \vdots\\
 F_{j,\mu}^r(z_j;\xi)
 \end{pmatrix}
 =p_{j,\mu-1}(z_j;\xi)
 \begin{pmatrix}
 \xi^1\\
 \xi^2\\
 \vdots\\
 \xi^r
 \end{pmatrix}
 \qquad(\mu\ge2).
 \end{gathered}
\end{equation}
In this case, \eqref{ci:inverse-additive} becomes
\[
 \begin{pmatrix}
 w_j^1\\
 w_j^2\\
 \vdots\\
 w_j^r
 \end{pmatrix}
 =\left(1+\sum_{\mu\ge2}p_{j,\mu-1}(z_j;u_j)\right)
 \begin{pmatrix}
 u_j^1\\
 u_j^2\\
 \vdots\\
 u_j^r
 \end{pmatrix}.
\]
Since the common factor has constant term $1$, both the zero set of each component
and the ratios between the components are preserved.

\begin{lemma}\label{ci:formal-additive}
 In the setting of Theorem~\ref{main:linearization}, suppose that $(Y,X)$ is of infinite type
 and $L|_Y$ is non-torsion. Then the unique formal correction in Lemma~\ref{hyp:formal}
 can be written in the form \eqref{ci:common-factor}.
\end{lemma}
\begin{proof}
 The case $r=1$ is immediate, so assume $r\ge2$.
 For a nonzero linear form $\ell(\xi)=\sum_{\lambda=1}^r\ell_\lambda\xi^\lambda$,
 equation \eqref{eq:common-transition} gives
 \[
 t_{jk}\sum_{\lambda=1}^r\ell_\lambda w_k^\lambda
 =(1+a_{jk})\sum_{\lambda=1}^r\ell_\lambda w_j^\lambda.
 \]
 These functions define
 $D_\ell:=\{\sum_{\lambda=1}^r\ell_\lambda s^\lambda=0\}$,
 which is smooth near $Y$ because $w_j$ is a system of normal coordinates.
 Moreover, $N_{Y/D_\ell}\cong(L|_Y)^{\oplus(r-1)}$ is unitary flat.
 Make a constant unitary change of the normal coordinates so that $D_\ell$
 is the zero set of the first component.

 The formal inductive construction in \cite[Claim~4.3(b), Lemma~4.4(c)]{K2}
 gives a correction preserving this hypersurface.
 Since $L|_Y$ is non-torsion, the uniqueness in Lemma~\ref{hyp:formal} shows that,
 after returning to the original coordinates, this correction agrees with the original one.
 Thus the same correction preserves every $D_\ell$, and in each degree
 $\ell(\xi)=0$ implies $\ell(F_{j,\mu}(z_j;\xi))=0$.
 Therefore $F_{j,\mu}(z_j;\xi)$ is proportional to $\xi$.
 Since each component $F_{j,\mu}^\lambda$ is also divisible by $\xi^\lambda$,
 the common quotient $p_{j,\mu-1}$ is a polynomial of degree $\mu-1$
 with holomorphic coefficients on $U_j$, giving \eqref{ci:common-factor}.
\end{proof}

\section{Reduction to the hypersurface case}\label{sec:direction-plan}\label{sec:ci-proof}

Corollary~\ref{hyp:linearization} follows from Theorem~\ref{main:linearization}
by taking $r=1$ and $L=[Y]$. In this section, we prove the converse reduction.

\begin{proposition}\label{red:to-hypersurface}
 Suppose that the assertion of Corollary~\ref{hyp:linearization} holds for every
 connected compact K\"ahler manifold and every connected smooth closed hypersurface in it.
 Then Theorem~\ref{main:linearization} holds in every codimension $r\ge1$.
\end{proposition}

We use the setting of Theorem~\ref{main:linearization} and \S\ref{sec:local-data}.
The case $r=1$ is precisely the hypothesis, and the case where $L|_Y$ is torsion
was settled in \S\ref{sec:formal-prelim}. We therefore assume that $r\ge2$ and $L|_Y$ is non-torsion.
By fixing the ratios of the sections, we construct compact ambient spaces in which $Y$ is a hypersurface.
Lemma~\ref{ci:formal-additive} allows us to make corrections by multiplying all components
by a common factor, so their restrictions give corrections in one variable.
The assumed corollary gives convergence of these one-variable series;
Baire's theorem and Cauchy's estimates then yield convergence in all normal directions.

For a direction parameter
$v=(v_2,v_3,\ldots,v_r)\in\mathbb C^{r-1}$, consider the closed analytic subset of $X$
\begin{equation}\label{red:direct-slice}
 \widehat S_v:=\{x\in X\mid s^a(x)-v_as^1(x)=0\ (2\le a\le r)\}.
\end{equation}
This is obtained by fixing the ratios $s^a/s^1=v_a$ and adjoining the common zero set $Y$.
Near $Y$, its equations are
\begin{equation}\label{red:local-slice}
 w_j^a=v_aw_j^1\quad(2\le a\le r),\qquad
 w_j=(w_j^1,v_2w_j^1,v_3w_j^1,\ldots,v_rw_j^1).
\end{equation}
Thus $\widehat S_v$ is smooth along $Y$ for every $v$.
Let $S_v$ denote the connected component of $\widehat S_v$ containing $Y$.
Since $Y$ is connected, this component is uniquely determined.
To apply the hypersurface result, we need directions for which the ambient space
is also smooth away from $Y$, while remaining compact. The following lemma provides such directions.

\begin{lemma}\label{ci:compact-slices}
 In the complete intersection setting of Theorem~\ref{main:linearization}, assume that $r\ge2$.
 There exists a nonempty open subset $\Omega\subset\mathbb C^{r-1}$ such that
 $\widehat S_v$ is smooth for every $v\in\Omega$.
 For each such $v$, the space $S_v$ is a connected compact K\"ahler manifold of dimension $d+1$,
 $Y\subset S_v$ is a smooth hypersurface, and
 \[
 L|_{S_v}\cong[Y]_{S_v},\qquad N_{Y/S_v}\cong L|_Y.
 \]
\end{lemma}

\begin{proof}
 On the open set where $s^1\ne0$, consider the holomorphic map given by the ratios of the sections,
 \[
 f:X\setminus\{s^1=0\}\longrightarrow\mathbb C^{r-1},\qquad
 f=\left(\frac{s^2}{s^1},\frac{s^3}{s^1},\ldots,\frac{s^r}{s^1}\right).
 \]
 If $s^1=0$ at a point of $\widehat S_v$, then all the sections vanish there, so the point lies in $Y$.
 Hence $\widehat S_v\setminus Y=f^{-1}(v)$, and any direction for which this part is singular
 is a critical value of $f$. By Sard's theorem, the set of critical values has measure zero.
 Since \eqref{red:local-slice} shows that $\widehat S_v$ is always smooth along $Y$,
 there exist directions for which $\widehat S_v$ is smooth.

 To show that the set of such directions is open, we also use compactness of $X$.
 Let $\Sigma$ be the subset of $X\times\mathbb C^{r-1}$ consisting of points
 satisfying the equations in \eqref{red:direct-slice} at which
 the differentials of these $r-1$ equations have rank less than $r-1$.
 At a common zero of the equations, this rank is independent of the local frame of $L$.
 The set $\Sigma$ is closed, and its image in the parameter space is closed because $X$ is compact.
 This image is exactly the set of critical values of $f$. Let $\Omega$ be its complement.
 Then $\Omega$ is nonempty and open, and for every $v\in\Omega$ the differentials
 of the defining equations are independent at every point of $\widehat S_v$.

 For $v\in\Omega$, the space $\widehat S_v$ is a compact complex submanifold
 of dimension $(d+r)-(r-1)=d+1$. Its connected component $S_v$ has the same dimension.
 Restricting a K\"ahler form on $X$ shows that $S_v$ is K\"ahler.
 The zero set of $s^1|_{S_v}$ is exactly $Y$, with multiplicity $1$,
 since $w_j^1$ is a normal coordinate in \eqref{red:local-slice}.
 Thus $L|_{S_v}\cong[Y]_{S_v}$, and restriction to $Y$ gives the asserted isomorphism of normal bundles.
\end{proof}

Fix a nonempty open subset $\Omega\subset\mathbb C^{r-1}$ as in Lemma~\ref{ci:compact-slices}.

\begin{figure}[htbp]
\centering
\begin{tikzpicture}[font=\small,>=Stealth]
\node[font=\small\bfseries,text=inkblue] at (0.25,3.45)
  {Directional slices through $Y$};
\node[font=\small\bfseries,text=inkblue] at (6.8,3.45)
  {Normal cross section};

\begin{scope}[x={(1.10cm,-0.27cm)},y={(0.55cm,0.67cm)},z={(0cm,1cm)}]
  \fill[inkblue!4] (-1.85,-1.85,0)--(1.85,-1.85,0)--
    (1.85,1.85,0)--(-1.85,1.85,0)--cycle;
  \draw[inkblue!20,dashed] (-1.85,-1.85,0)--(1.85,-1.85,0)--
    (1.85,1.85,0)--(-1.85,1.85,0)--cycle;

  \fill[black!5,fill opacity=.55] (0,-1.80,-1.35)--(0,1.80,-1.35)--
    (0,1.80,1.35)--(0,-1.80,1.35)--cycle;
  \draw[black!35,densely dashed] (0,-1.80,-1.35)--(0,1.80,-1.35)--
    (0,1.80,1.35)--(0,-1.80,1.35)--cycle;
  \fill[black!4,fill opacity=.55] (-1.80,0,-1.35)--(1.80,0,-1.35)--
    (1.80,0,1.35)--(-1.80,0,1.35)--cycle;
  \draw[black!35,densely dashed] (-1.80,0,-1.35)--(1.80,0,-1.35)--
    (1.80,0,1.35)--(-1.80,0,1.35)--cycle;

  \foreach \a/\b/\col in {
    .4856/.8742/inkblue,
    .8944/.4472/inkgreen,
    .8575/-.5145/inkorange} {
    \fill[\col,fill opacity=.075]
      ({-1.65*\a},{-1.65*\b},-1.35)--
      ({1.65*\a},{1.65*\b},-1.35)--
      ({1.65*\a},{1.65*\b},1.35)--
      ({-1.65*\a},{-1.65*\b},1.35)--cycle;
    \draw[\col!70,line width=.55pt]
      ({-1.65*\a},{-1.65*\b},-1.35)--
      ({1.65*\a},{1.65*\b},-1.35)--
      ({1.65*\a},{1.65*\b},1.35)--
      ({-1.65*\a},{-1.65*\b},1.35)--cycle;
    \draw[\col!50,dashed]
      ({-1.65*\a},{-1.65*\b},0)--(0,0,0);
    \draw[-{Stealth[length=2.1mm]},\col,line width=1.25pt]
      (0,0,0)--({1.65*\a},{1.65*\b},0);
  }
  \draw[black!45,densely dashed] (-1.80,0,0)--(1.80,0,0);
  \draw[black!45,densely dashed] (0,-1.80,0)--(0,1.80,0);

  \draw[black!80,line width=1.4pt] (0,0,-2.45)--(0,0,2.45);
  \node[above,text=black!85] at (0,0,2.45) {$Y$};
  \fill[black!85] (0,0,0) circle[radius=1.8pt];
  \node[below left,fill=white,inner sep=1.3pt] at (0,0,0) {$p$};

  \node[anchor=east,text=black!65,fill=white,inner sep=2pt]
    at (-1.80,0,1.35) {$\{w_j^2=0\}$};
  \node[anchor=south west,text=black!65,fill=white,inner sep=2pt]
    at (0,1.80,1.35) {$\{w_j^1=0\}$};
  \coordinate (tvone) at ({1.65*.8575},{-1.65*.5145},1.35);
  \coordinate (tvtwo) at ({1.65*.8944},{1.65*.4472},1.35);
  \coordinate (tvthree) at ({1.65*.4856},{1.65*.8742},1.35);
\end{scope}
\draw[inkorange!70] (tvone)--(2.65,.47);
\node[anchor=west,text=inkorange,fill=white,inner sep=1pt] at (2.65,.47) {$S_{v^{(1)}}$};
\draw[inkgreen!70] (tvtwo)--(2.65,1.35);
\node[anchor=west,text=inkgreen,fill=white,inner sep=1pt] at (2.65,1.35) {$S_{v^{(2)}}$};
\draw[inkblue!70] (tvthree)--(2.65,2.12);
\node[anchor=west,text=inkblue,fill=white,inner sep=1pt] at (2.65,2.12) {$S_{v^{(3)}}$};

\begin{scope}[shift={(6.45,0)}]
  \fill[inkblue!4] (-1.65,-1.65) rectangle (2.15,1.95);
  \draw[inkblue!20,dashed] (-1.65,-1.65) rectangle (2.15,1.95);
  \draw[black!45,densely dashed] (-1.50,0)--(2.05,0);
  \draw[black!45,densely dashed] (0,-1.50)--(0,1.85);
  \foreach \a/\b/\col in {
    .8575/-.5145/inkorange,
    .8944/.4472/inkgreen,
    .4856/.8742/inkblue} {
    \draw[\col!50,dashed] ({-1.40*\a},{-1.40*\b})--(0,0);
    \draw[-{Stealth[length=2.1mm]},\col,line width=1.25pt]
      (0,0)--({1.70*\a},{1.70*\b});
  }
  \fill[black!85] (0,0) circle[radius=1.8pt];
  \node[below left,fill=white,inner sep=1.3pt] at (0,0) {$p$};
  \node[anchor=north west,text=inkorange] at (1.37,-.86) {$v^{(1)}$};
  \node[anchor=south west,text=inkgreen] at (1.43,.75) {$v^{(2)}$};
  \node[anchor=south west,text=inkblue] at (.78,1.47) {$v^{(3)}$};
  \node[anchor=south east,text=black!65,fill=white,inner sep=2pt]
    at (-.05,1.75) {$w_j^1=0$};
  \node[anchor=west,text=black!65,fill=white,inner sep=2pt]
    at (2.17,0) {$w_j^2=0$};
\end{scope}
\node[align=center,text=inkblue] at (6.8,-2.25)
  {Arrows point along $(1,v_2^{(i)})$\\Planes of matching color: $S_{v^{(i)}}$};
\node[align=center] at (.2,-3.05)
  {$S_v=\{w_j^2=v_2w_j^1\}$ contains $Y$ as a hypersurface};
\end{tikzpicture}
\caption{Directional slices in codimension $r=2$.}
\label{fig:directions}
\end{figure}
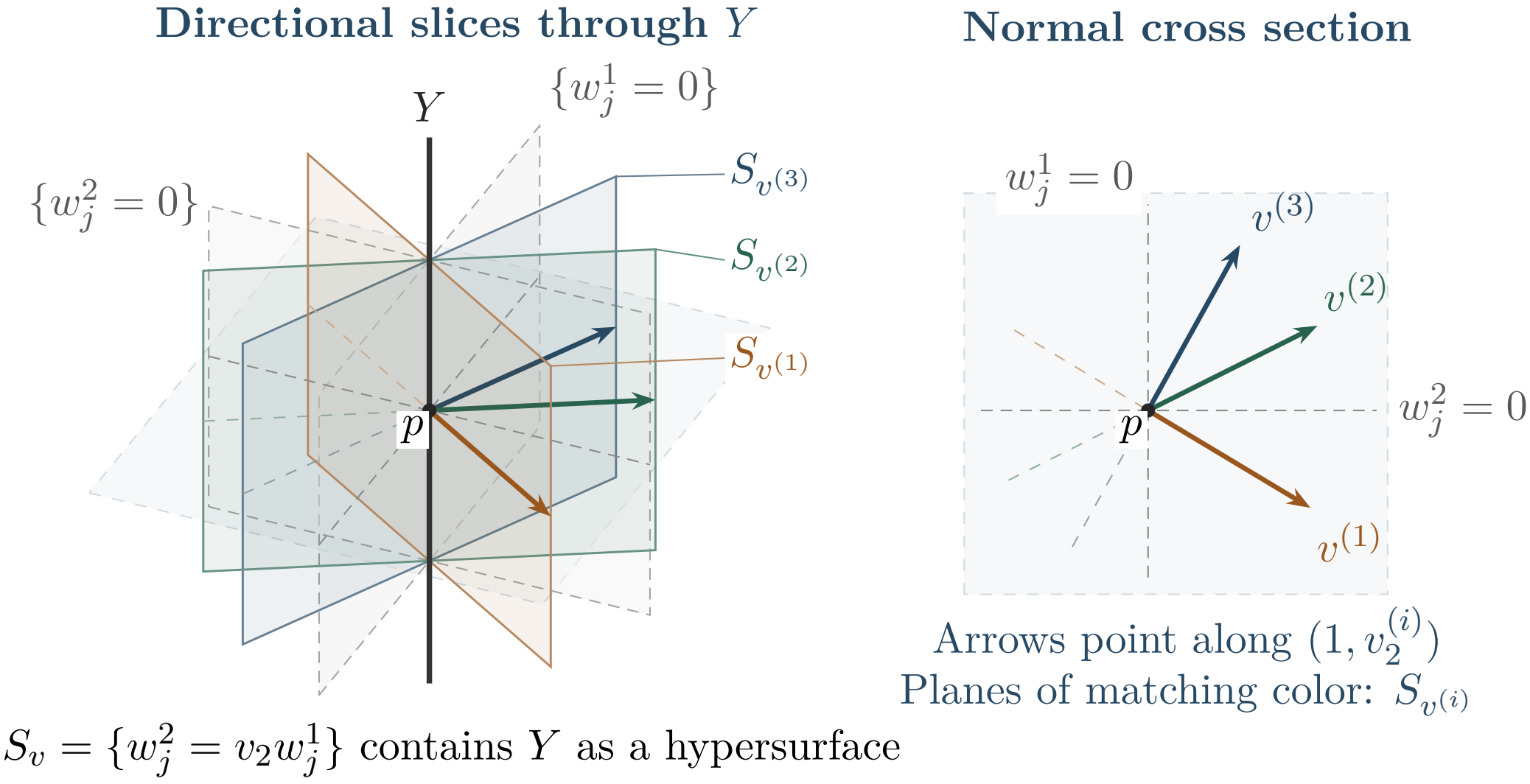

By Lemma~\ref{ci:formal-additive} and \eqref{ci:common-factor},
we can write $u_j=u_{j,v}\,(1,v)$ on $S_v$, where $u_{j,v}$ is
the first component of the formal coordinates restricted to the direction $v$.
Set
\[
 F_{j,\mu}^{(v)}(z_j):=F_{j,\mu}^1(z_j;(1,v)).
\]
The restricted inverse transformation is then
\begin{equation}\label{ci:restricted-series}
 w_j^1=u_{j,v}+\sum_{\mu\ge2}F_{j,\mu}^{(v)}(z_j)u_{j,v}^{\mu}.
\end{equation}
Since \eqref{ci:common-factor} gives
\[
 F_{j,\mu}^{(v)}(z_j)=p_{j,\mu-1}(z_j;(1,v)),
\]
the coefficient $F_{j,\mu}^{(v)}$ is a polynomial in $v$ of degree at most $\mu-1$.

Once a holomorphic linearization with the prescribed first-order normalization has been obtained
in each direction, uniqueness in Lemma~\ref{hyp:formal} identifies the Taylor coefficients
of its inverse with $F_{j,\mu}^{(v)}$. Thus the holomorphic solutions in different directions
can be compared as restrictions of the same formal series in several variables.

Even if \eqref{ci:restricted-series} converges in each direction, its radius of convergence may depend on the direction.
We need a common geometric bound for the original coefficients $F_{j,\alpha}$ in several variables.
It suffices to obtain an exponential bound, uniform in the degree, on \emph{one small polydisc} in the space of directions.
Baire's theorem provides such a polydisc, and Cauchy's estimates and homogeneity extend the bound to all normal directions.

\begin{lemma}\label{ci:baire-convergence}
 Let $r\ge2$, and consider the formal series \eqref{ci:inverse-additive}
 satisfying \eqref{ci:common-factor}.
 Suppose that, for every $v\in\Omega$, the series
 $\sum_{\mu\ge2}F_{j,\mu}^{(v)}(z_j)\zeta^\mu$ in the variable $\zeta$
 converges to a holomorphic function
 in a neighborhood of every $\overline{U_j^*}\times\{0\}$.
 Then there exists a constant $B\ge1$ such that
 \[
 \max_j\sup_{z_j\in\overline{U_j^*}}\|F_{j,\alpha}(z_j)\|
 \le B^{|\alpha|-1}\qquad(|\alpha|\ge2),
 \]
 and $\sum_{\mu\ge2}F_{j,\mu}(z_j;u_j)$ converges locally uniformly on
 $U_j^*\times\{u_j\mid\max_a|u_j^a|<B^{-1}\}$.
 The series $\sum_{\mu\ge2}p_{j,\mu-1}(z_j;u_j)$ also converges on the same domain.
\end{lemma}

\begin{proof}
 Choose a closed polydisc $D$ with nonempty interior contained in $\Omega$.
 For each $v\in D$, the assumed convergence and compactness of $\overline{U_j^*}$ give
 constants $C_v,R_v>0$ such that
 \[
 \max_j\sup_{\overline{U_j^*}}|F_{j,\mu}^{(v)}|
 \le C_vR_v^{-\mu}\qquad(\mu\ge2).
 \]
 We can choose $N_v\in\mathbb Z_{\ge1}$ so that the right-hand side is bounded by $N_v^{\mu-1}$.
 For each $N\in\mathbb Z_{\ge1}$, set
 \[
 E_N:=\left\{v\in D\;\middle|\;
 \max_j\sup_{\overline{U_j^*}}|F_{j,\mu}^{(v)}|\le N^{\mu-1}
 \text{ for all }\mu\ge2\right\}.
 \]
 Then $D=\bigcup_{N\in\mathbb Z_{\ge1}}E_N$.
 The closedness of each $E_N$ follows from polynomial dependence on $v$ and compactness of $\overline{U_j^*}$.
 By Baire's theorem applied to the complete metric space $D$, one can take $N\in\mathbb Z_{\ge1}$
 such that $E_N$ has nonempty relative interior in $D$.
 Hence we can choose $v^*=(v_2^*,v_3^*,\ldots,v_r^*)\in\operatorname{Int}D$ and $\epsilon>0$ such that
 \[
 \{v\mid |v_a-v_a^*|\le\epsilon\ (2\le a\le r)\}\subset E_N.
 \]
 On this polydisc, the bound holds uniformly in the degree.

 Expand around $v^*$ as
 \[
 F_{j,\mu}^{(v)}(z_j)
 =\sum_{|\beta|\le\mu-1}c_{j,\mu,\beta}(z_j)(v-v^*)^\beta,
 \qquad\beta=(\beta_2,\beta_3,\ldots,\beta_r)\in\mathbb Z_{\ge0}^{r-1},
 \]
 where $(v-v^*)^\beta=\prod_{a=2}^r(v_a-v_a^*)^{\beta_a}$.
 Cauchy's integral formula gives
 \[
 \max_j\sup_{\overline{U_j^*}}|c_{j,\mu,\beta}|
 \le N^{\mu-1}\epsilon^{-|\beta|}.
 \]
 By \eqref{ci:common-factor} and homogeneity of degree $\mu-1$, we obtain the polynomial identity
 \[
 F_{j,\mu}(z_j;\xi)
 =\left(\sum_{|\beta|\le\mu-1}c_{j,\mu,\beta}(z_j)
 (\xi^1)^{\mu-1-|\beta|}
 \prod_{a=2}^r(\xi^a-v_a^*\xi^1)^{\beta_a}\right)
 \begin{pmatrix}\xi^1\\\xi^2\\\vdots\\\xi^r\end{pmatrix}.
 \]
 This is derived for $\xi^1\ne0$ and extends to $\xi^1=0$ as a polynomial identity.
 Set $B:=N\bigl(1+\sum_{a=2}^r(1+|v_a^*|)/\epsilon\bigr)\ge1$.
 On $\max_a|\xi^a|\le1$, the common factor $p_{j,\mu-1}(z_j;\xi)$ on the right-hand side is bounded by
 \[
 N^{\mu-1}
 \sum_{|\beta|\le\mu-1}\prod_{a=2}^r
 \left(\frac{1+|v_a^*|}{\epsilon}\right)^{\beta_a}
 \le B^{\mu-1}.
 \]
 The last inequality follows from the multinomial expansion of $(B/N)^{\mu-1}$.
 Hence $\|F_{j,\mu}\|\le B^{\mu-1}$ on the same unit polydisc.
 Another application of Cauchy's formula gives the asserted coefficient bound for $F_{j,\alpha}$.

 Moreover, homogeneity gives
 \[
 \|F_{j,\mu}(z_j;u_j)\|\le B^{\mu-1}\|u_j\|^\mu.
 \]
 Comparison with a geometric series therefore gives uniform convergence on compact subsets of $\|u_j\|<B^{-1}$.
 The common factor $p_{j,\mu-1}(z_j;u_j)$ is also bounded by $(B\|u_j\|)^{\mu-1}$,
 so its sum converges locally uniformly as well.
\end{proof}

\begin{proof}[Proof of Proposition~\ref{red:to-hypersurface}]
 Fix the formal inverse transformation \eqref{ci:inverse-additive} of Lemma~\ref{ci:formal-additive}.
 For $v\in\Omega$ as in Lemma~\ref{ci:compact-slices}, its restriction is \eqref{ci:restricted-series}.
 Since \eqref{ci:common-factor} multiplies every component by the same factor,
 the systems of defining functions obtained by inverting the finite truncations can also be restricted to $S_v$,
 where they glue linearly to every finite order. Thus $(Y,S_v)$ is of infinite type.

 For every $v\in\Omega$, apply the assumed Corollary~\ref{hyp:linearization}
 to $S_v$ and $L|_{S_v}\cong[Y]_{S_v}$.
 We can choose holomorphic defining functions with the prescribed first-order normalization such that
 \[
 t_{jk}u_{k,v}=u_{j,v},\qquad u_{j,v}=w_j^1+O((w_j^1)^2).
 \]
 Expanding the holomorphic inverse transformation with $z_j$ fixed gives
 \[
 w_j^1=u_{j,v}+\sum_{\mu\ge2}\widetilde F_{j,\mu}^{(v)}(z_j)u_{j,v}^{\mu}.
 \]
 By uniqueness in Lemma~\ref{hyp:formal}, these coefficients agree with the previously fixed $F_{j,\mu}^{(v)}$.

 For each direction, the holomorphic inverse transformations are defined near all of $Y$,
 so they have a common positive radius of convergence over the finitely many sets $\overline{U_j^*}$.
 Lemma~\ref{ci:baire-convergence} now shows that
 \[
 u_j+\sum_{\mu\ge2}F_{j,\mu}(z_j;u_j)
 \]
 converges in all normal directions over each $U_j^*$.
 Its derivative in the normal directions at $u_j=0$ is the identity,
 so its inverse $u_j=u_j(z_j,w_j)$ is holomorphic in a neighborhood of $U_j^*$.
 Since all Taylor coefficients in the formal gluing identities agree,
 the convergent transformations also satisfy $t_{jk}u_k=u_j$.

 The same lemma gives convergence of $\sum_{\mu\ge2}p_{j,\mu-1}(z_j;u_j)$, so we can write
 \[
 w_j=\lambda_j u_j,\qquad \lambda_j|_{U_j^*}=1
 \]
 for holomorphic units $\lambda_j$.
 Let $e_j$ be the original local frame in which $s^a=w_j^ae_j$, and set $e'_j:=\lambda_je_j$.
 Then $s^a=u_j^ae'_j$. The identity $t_{jk}u_k=u_j$ gives $e'_k=t_{jk}e'_j$,
 so $L$ is unitary flat on a neighborhood of $Y$.
 Since $\lambda_j|_{U_j^*}=1$, we also have $du_j|_{U_j^*}=dw_j|_{U_j^*}$.
 This proves all the assertions of the theorem.
\end{proof}

\section{Proofs of the main results}\label{sec:main-proof}

By Proposition~\ref{red:to-hypersurface}, it suffices to prove Corollary~\ref{hyp:linearization}.
We henceforth work in the hypersurface setting.

\subsection{Outline of the proof}\label{sec:outline}\label{res:section}

By \S\ref{sec:formal-prelim} and \cite[Theorem~4.4]{CLPT},
it suffices to prove Corollary~\ref{hyp:linearization} under the assumption that
no positive tensor power of $N_{Y/X}$ is the restriction of a unitary flat line bundle on $X$.
In particular, $N_{Y/X}$ is non-torsion.
We follow Ueda's method \cite[\S4, nos.~2--4]{U}
and bound the formal coefficients $F_{j,\mu}$ constructed in \S\ref{sec:formal-prelim}
by a convergent majorant series
(see also \cite[\S4.5]{K2} and \cite[\S2.8, \S3.2]{K3}).
In place of the usual Ueda estimate \cite[Lemma~4]{U},
we estimate the constant terms from the Laurent principal parts that give rise to the correction equations.
The constant and radius in the following proposition are independent of the pole order and the coefficient bundle.

\begin{proposition}\label{res:uniform}
 Let $X$ be a connected compact K\"ahler manifold and $Y\subset X$ a connected smooth closed hypersurface,
 and assume that $N_{Y/X}$ is unitary flat.
 Suppose that, for every $m\in\mathbb Z_{\ge1}$ and every unitary flat line bundle $F\to X$,
 \begin{equation}\label{res:no-flat-extension}
 F|_Y\not\cong N_{Y/X}^m.
 \end{equation}
 Fix the covering and coordinates of \S\ref{sec:local-data}.
 Then there exist constants $C>0$ and $0<\rho\le\rho_0$ such that the following holds
 for every nontrivial unitary flat line bundle $E\to Y$ and every integer $\nu\ge1$.

 Let $\widetilde E\to V$ be the flat extension of $E$.
 As in \S\ref{sec:local-data}, let $\epsilon_j$ be a parallel unit frame of $\widetilde E$ on $V_j$,
 and define the locally constant functions $\tau_{jk}\in\mathrm U(1)$ by $\epsilon_k=\tau_{jk}\epsilon_j$.
 Regard the local sections
 \[
 q_j\epsilon_j\in H^0(V_j,\widetilde E\otimes[\nu Y])
 \]
 as $\widetilde E$-valued meromorphic sections with poles of order at most $\nu$ along $Y$,
 and set $q=\{(V_j,q_j)\}_{j\in J}$. Suppose that
 \[
 \tau_{jk}q_k-q_j=O(w_j).
 \]
 Write the Laurent expansions as
 \[
 q_j=P_j+h_j+O(w_j),\qquad
 P_j(z_j,w_j)=\sum_{\ell=1}^{\nu}p_{j,\ell}(z_j)w_j^{-\ell},
 \]
 and set $P=\{(V_j,P_j)\}_{j\in J}$ and $h=\{(U_j,h_j)\}_{j\in J}$.
 Then
 \[
 \|h\|_{\mathcal U}\le C \|P\|_{\mathcal U\times S_{\rho}^1}.
 \]
 The constants $C,\rho$ are independent of $E,\nu,q$.
\end{proposition}

We prove Proposition~\ref{res:uniform} in \S\ref{res:proof}.
Assuming it for now, we describe the proof of Corollary~\ref{hyp:linearization}.

If $\tau_{jk}P_k-P_j$ extends holomorphically for the principal parts $P_j$, then
\[
 \gamma_{jk}:=(\tau_{jk}P_k-P_j)|_{U_j\cap U_k},\qquad
 \gamma:=\{(U_j\cap U_k,\gamma_{jk})\}_{j,k\in J}
\]
is the coefficient representation of an $E$-valued $1$-cocycle.
The gluing condition for the constant terms is
\begin{equation}\label{res:correction-equation}
 \tau_{jk}h_k-h_j=-\gamma_{jk}.
\end{equation}
This is solvable if $[\gamma]=0\in H^1(Y,E)$, and the solution is unique
because $H^0(Y,E)=0$ \cite[Lemma~2.1]{K2}.
The proposition bounds this solution by the norm of the principal parts on a circle.
It also applies to $q_j=P_j+h_j$, with the positive-degree terms discarded.
Moreover, since $P_j$ is a finite polynomial in $1/w_j$, we have
\[
 |P_j(z_j,w_j)|\le \|P\|_{\mathcal U\times S_{\rho}^1}\quad(|w_j|\ge\rho),\qquad
 \|P\|_{\mathcal U\times S_{\rho'}^1}\ge \|P\|_{\mathcal U\times S_{\rho}^1}\quad(0<\rho'\le\rho).
\]

Write $\widetilde{N_{Y/X}}\to V$ for the flat extension of $N_{Y/X}$.
At the $m$th stage of the linearization, we apply the proposition with
\[
 E=N_{Y/X}^{-m},\quad \nu=m,\quad
 \widetilde E=\widetilde{N_{Y/X}}^{-m}.
\]

To estimate the next coefficient $F_{j,m+1}$, we use the system of type $m$ before correction.
Fix the coefficients of Lemma~\ref{hyp:formal}.
Take $C,\rho$ from Proposition~\ref{res:uniform}, and write
\begin{equation}\label{hyp:coefficient-norm}
M_m:=\max_{j\in J}\sup_{U_j}|F_{j,m+1}|\qquad(m\ge1)
\end{equation}
for the size of the coefficients. We first examine the first two stages.

For $m=1$, we have $u_j^{[0]}=w_j$, so the negative power before correction
and its principal part and constant term are
\[
q_{j,1}=\frac1{w_j},\qquad P_{j,1}=\frac1{w_j},\qquad Q_{j,1}=0.
\]
For the inverse function after the first correction, we have
\[
\frac1{u_j^{[1]}}=\frac1{w_j}+F_{j,2}+O(w_j).
\]
The principal part is unchanged, and $F_{j,2}$ appears as the constant term.
By \eqref{hyp:finite-flatness}, these negative powers glue through the constant term
in parallel frames of $\widetilde{N_{Y/X}}^{-1}$.
Set $P_1:=\{(V_j,P_{j,1})\}_{j\in J}$. Applying Proposition~\ref{res:uniform} to
$P_{j,1}+F_{j,2}$ gives
\[
M_1\le C \|P_1\|_{\mathcal U\times S_{\rho}^1}=\frac C\rho.
\]

Next take $m=2$. Inverting $w_j=u_j^{[1]}+F_{j,2}(u_j^{[1]})^2$ gives
\[
u_j^{[1]}=w_j-F_{j,2}w_j^2+2F_{j,2}^2w_j^3+O(w_j^4).
\]
Hence
\[
q_{j,2}=\frac1{2(u_j^{[1]})^2}
=\underbrace{\frac1{2w_j^2}+\frac{F_{j,2}}{w_j}}_{P_{j,2}}
 \underbrace{-\frac12F_{j,2}^2}_{Q_{j,2}}+O(w_j).
\]
Using the local inverse function $u_j^{[2]}$ obtained by adding the next coefficient $F_{j,3}$
leaves the principal part unchanged and gives the constant term
\[
c_{j,2}=F_{j,3}-\frac12F_{j,2}^2.
\]
These negative powers glue through the constant term in parallel frames of $\widetilde{N_{Y/X}}^{-2}$.
Setting $P_2:=\{(V_j,P_{j,2})\}_{j\in J}$, we have
\[
\|P_2\|_{\mathcal U\times S_{\rho}^1}\le\frac1{2\rho^2}+\frac{M_1}{\rho}.
\]
Apply Proposition~\ref{res:uniform} to $P_{j,2}+c_{j,2}$, retaining terms through the constant term.
The triangle inequality gives
\[
M_2\le C\left(\frac1{2\rho^2}+\frac{M_1}{\rho}\right)+\frac12M_1^2.
\]
Thus the next correction coefficient is bounded in terms of the known coefficients alone.

The following formulas allow us to proceed in the same way in arbitrary degree.
\begin{lemma}\label{hyp:laurent}
For the local inverse functions of Lemma~\ref{hyp:formal}, set
\[
q_{j,m}:=\frac1m\bigl(u_j^{[m-1]}\bigr)^{-m}
\qquad(m\ge1).
\]
The Laurent expansion of $q_{j,m}$ in the initial coordinate $w_j$ is
\[
q_{j,m}=P_{j,m}+Q_{j,m}+O(w_j),
\]
where
\begin{align}
P_{j,m}
&=\sum_{\ell=1}^{m}\frac{w_j^{-\ell}}{\ell}
[\xi^{m-\ell}]
\left(1+\sum_{\nu=1}^{m-1}F_{j,\nu+1}(z_j)\xi^\nu\right)^\ell,
\label{hyp:principal-formula}\\
Q_{j,m}
&=\sum_{k=2}^{m}\frac{(-1)^{k+1}}{k}
[\xi^m]\left(\sum_{\nu=1}^{m-1}F_{j,\nu+1}(z_j)\xi^\nu\right)^k.
\label{hyp:known-polynomial}
\end{align}
In particular, $Q_{j,1}=0$, and both $P_{j,m}$ and $Q_{j,m}$ are determined solely by
the known coefficients $F_{j,\nu}$ $(2\le\nu\le m)$.
Setting
\[
c_{j,m}:=F_{j,m+1}+Q_{j,m},
\]
we have
\begin{equation}\label{hyp:q-gluing}
t_{jk}^{-m}(P_{k,m}+c_{k,m})-(P_{j,m}+c_{j,m})=O(w_j).
\end{equation}
\end{lemma}
\begin{proof}
Fix $z_j$ and write the $(m-1)$st stage of \eqref{hyp:finite-inverse} as
\[
w_j=\xi\left(1+\sum_{\nu=1}^{m-1}F_{j,\nu+1}\xi^\nu\right),
\qquad \xi=u_j^{[m-1]}.
\]
Here $d$ denotes differentiation in this single variable.
Expressing the coefficient of $w_j^{-\ell}$ $(1\le\ell\le m)$ as a residue and changing variables, we obtain
\begin{align*}
\Res_{w_j=0}\bigl(q_{j,m}w_j^{\ell-1}\,dw_j\bigr)
&=\frac1{m\ell}\Res_{\xi=0}
  \bigl(\xi^{-m}\,d(w_j(\xi)^\ell)\bigr)\\
&=\frac1\ell\Res_{\xi=0}
  \bigl(\xi^{-m-1}w_j(\xi)^\ell\,d\xi\bigr)\\
&=\frac1\ell[\xi^{m-\ell}]
  \left(1+\sum_{\nu=1}^{m-1}F_{j,\nu+1}\xi^\nu\right)^\ell.
\end{align*}
The second equality uses the vanishing of the residue of the total differential $d(\xi^{-m}w_j(\xi)^\ell)$.
Summing over $\ell$ gives \eqref{hyp:principal-formula}.

The constant term can also be expressed as a residue.
Since $dw_j/w_j=d\xi/\xi+d\log(w_j/\xi)$, we have
\begin{align*}
Q_{j,m}
&=\Res_{w_j=0}\left(q_{j,m}\frac{dw_j}{w_j}\right)\\
&=\frac1m\Res_{\xi=0}\left[
 \xi^{-m}\left\{\frac{d\xi}{\xi}
 +d\log\left(1+\sum_{\nu=1}^{m-1}F_{j,\nu+1}\xi^\nu\right)\right\}\right]\\
&=[\xi^m]\log\left(1+\sum_{\nu=1}^{m-1}F_{j,\nu+1}\xi^\nu\right).
\end{align*}
Since $m\ge1$, the term involving $d\xi/\xi$ contributes no residue.
In the logarithmic term, the factor $m$ from differentiation cancels $1/m$.
Expanding the logarithm gives \eqref{hyp:known-polynomial}, since the linear term contains no $\xi^m$
and the terms with $k>m$ do not contribute.

Using the next local inverse function $u_j^{[m]}$ amounts to adding
$F_{j,m+1}\xi^m$ inside the parentheses.
The coefficients of the principal part are unchanged because $m-\ell<m$,
whereas $F_{j,m+1}$ is added to the coefficient of degree $m$ in the logarithm. Hence
\[
\frac1m(u_j^{[m]})^{-m}=P_{j,m}+c_{j,m}+O(w_j).
\]
On the other hand, \eqref{hyp:finite-flatness} gives
\[
\frac1m(t_{jk}u_k^{[m]})^{-m}-\frac1m(u_j^{[m]})^{-m}=O(w_j).
\]
Discarding the positive-degree terms yields \eqref{hyp:q-gluing}.
\end{proof}

The local sections to which Proposition~\ref{res:uniform} is applied are $P_{j,m}+c_{j,m}$.
Their coefficients are extended as functions of $z_j$ alone, so these sections are defined on the fixed sets $V_j$.
Define the families
\[
P_m:=\{(V_j,P_{j,m})\}_{j\in J},\qquad
c_m:=\{(U_j,c_{j,m})\}_{j\in J}.
\]
Since $P_{j,m}$ is a finite polynomial in $w_j^{-1}$, it is this principal part that is estimated on the fixed circle.
The intermediate inverse function $u_j^{[m-1]}$ itself need not be defined as far as that circle.

We carry out the proofs of Corollary~\ref{hyp:linearization} and Theorem~\ref{main:linearization}
along these lines in \S\ref{sec:hyp-proof}.

\subsection{Proof of the uniform estimate}\label{res:proof}

We prove Proposition~\ref{res:uniform}. Fix a K\"ahler metric on $X$ and its restriction to $Y$.
Discarding the terms of positive degree, write $q_j=P_j+h_j$.
We first use local Cauchy estimates to reduce the proof to an estimate for the constant terms on the inner cover.

We use the covers $\mathcal U,\mathcal U^*$, the radii $R,\rho_0$, and the constant $c$
fixed in \S\ref{res:setting}.
Write the constant terms of the differences of the Laurent principal parts as
\[
 \gamma:=\{(U_j\cap U_k,\gamma_{jk})\}_{j,k\in J},\qquad
 \gamma_{jk}:=(\tau_{jk}P_k-P_j)|_{U_j\cap U_k}.
\]
The family of coefficients $h=\{(U_j,h_j)\}_{j\in J}$ satisfies
\eqref{res:correction-equation}.
Below we use \cite[Lemma~2.1]{K2} for the fact that holomorphic sections of unitary flat bundles are parallel
and that nontrivial unitary flat line bundles have no nonzero global holomorphic sections.

Since $P_k$ is a polynomial in $1/w_k$ that vanishes at $w_k=\infty$, the maximum principle gives
\[
 |P_k(z_k,w_k)|\le \|P\|_{\mathcal U\times S_{\rho}^1}
 \qquad(z_k\in U_k,\ |w_k|\ge\rho).
\]
For $p\in U_j\cap U_k^*$, fix $z_j=z_j(p)$.
The difference $\tau_{jk}P_k-P_j$ is holomorphic on this $j$-coordinate disc,
so its constant term can be extracted by Cauchy's integral formula.
The constant term of $P_j$ itself is zero, and hence
\[
 \gamma_{jk}(p)=\frac{1}{2\pi\sqrt{-1}}\int_{|w_j|=R}
 \tau_{jk}P_k\bigl(z_k(z_j(p),w_j),w_k(z_j(p),w_j)\bigr)
 \frac{dw_j}{w_j}.
\]
The circle is positively oriented. On it, $z_k\in U_k$ and $|w_k|\ge cR>\rho_0$,
so the preceding estimate applies even though the radius $\rho$ in the norm of the principal parts
differs from the integration radius $R$.
Thus, independently of the pole order,
\begin{equation}\label{res:gamma-bound}
 \max_{j,k}\sup_{U_j\cap U_k^*}|\gamma_{jk}|\le \|P\|_{\mathcal U\times S_{\rho}^1}
 \qquad(0<\rho\le\rho_0).
\end{equation}
The same maximum principle shows that $\|P\|_{\mathcal U\times S_{\rho}^1}$ does not decrease as $\rho$ decreases.

For each $p\in U_j$, choose $U_k^*$ containing $p$ and use $h_j=\tau_{jk}h_k+\gamma_{jk}$ to obtain
\begin{equation}\label{res:inner-to-outer}
 \|h\|_{\mathcal U}\le\|h\|_{\mathcal U^*}+\|P\|_{\mathcal U\times S_{\rho}^1}.
\end{equation}
It therefore suffices to prove
$\|h\|_{\mathcal U^*}\le C \|P\|_{\mathcal U\times S_{\rho}^1}$ for common constants $C,\rho>0$.
The inner cover ensures that the size of the constant terms is retained in the Montel limit below.

\subsubsection{A sequence of counterexamples and the proof strategy}\label{res:countersequence}

Suppose, for a contradiction, that no such $C,\rho$ exist.
Throughout, we pass to subsequences and discard finitely many terms, relabeling as needed.
For $\mu\in\mathbb Z_{>0}$, choose $0<\rho_\mu<\rho_0$ with
$\rho_\mu\downarrow0$ as $\mu\to\infty$, and rescale all the coefficients of each counterexample by the same scalar.
Write $E_\mu\to Y$ for the nontrivial unitary flat line bundle and $\widetilde E_\mu\to V$ for its flat extension.
Let $\epsilon_{j,\mu}$ be a parallel unit frame of $\widetilde E_\mu$ on $V_j$,
with transition constants $\tau_{jk,\mu}$, and write the families of coefficients as
\[
 \begin{aligned}
 P_\mu&:=\{(V_j,P_{j,\mu})\}_{j\in J},&
 h_\mu&:=\{(U_j,h_{j,\mu})\}_{j\in J},\\
 q_\mu&:=\{(V_j,q_{j,\mu})\}_{j\in J},&
 q_{j,\mu}&:=P_{j,\mu}+h_{j,\mu}(z_j).
 \end{aligned}
\]
Then
\begin{equation}\label{res:normalized-sequence}
 \|h_\mu\|_{\mathcal U^*}=1,\qquad
 \|P_\mu\|_{\mathcal U\times S_{\rho_\mu}^1}<\frac1\mu,\qquad
 \|h_\mu\|_{\mathcal U}\le1+\frac1\mu.
\end{equation}
The last inequality follows from \eqref{res:inner-to-outer}.
Because $\rho_\mu$ tends to zero, any sufficiently small fixed radius $\varepsilon>0$ satisfies
\[
 \|P_\mu\|_{\mathcal U\times S_{\varepsilon}^1}
 \le \|P_\mu\|_{\mathcal U\times S_{\rho_\mu}^1}\longrightarrow0
 \qquad\text{as }\mu\to\infty
\]
for all sufficiently large $\mu$.
Thus it suffices to derive a contradiction from a sequence of counterexamples
satisfying \eqref{res:normalized-sequence} and this convergence.

The varying bundles $E_\mu$ are flat line bundles on $Y$; no flat extension to $X$ is assumed.
Their character space
$\operatorname{Hom}(H_1(Y,\mathbb Z),\mathrm U(1))$ is compact,
and its identity component corresponds to $\operatorname{Pic}^0(Y)$.
After passing to a subsequence, we may assume that the characters of $E_\mu$ converge,
in the natural topology of this character group, to the character of a flat bundle $E_0$ as $\mu\to\infty$.

Apply Lemma~\ref{app:flat-deformation} to $E_\mu\otimes E_0^{-1}$, which converges to the trivial bundle,
and choose a smooth global unit frame $s_\mu$ in which its flat connection has the form
\begin{equation}\label{res:flat-gauge}
 d+(\bar\eta_\mu-\eta_\mu)\wedge,\quad
 \eta_\mu\in H^0(Y,\Omega_Y^1),\quad
 \|\eta_\mu\|_{L^2(Y)}\to0\quad\text{as }\mu\to\infty.
\end{equation}
On each coordinate ball $U_j$, choose a purely imaginary-valued function $\ell_{j,\mu}$ with
$d\ell_{j,\mu}=\bar\eta_\mu-\eta_\mu$ and value $0$ at the center.
Then $\ell_{j,\mu}\to0$ as $\mu\to\infty$ uniformly on each compact subset.
Let $e_{j,0}$ be a parallel unit frame of $E_0$ on $U_j$, with $e_{k,0}=\tau_{jk,0}e_{j,0}$.
Then
\[
 \epsilon'_{j,\mu}:=e^{-\ell_{j,\mu}}(e_{j,0}\otimes s_\mu)
 =\lambda_{j,\mu}\epsilon_{j,\mu}|_{U_j},\qquad \lambda_{j,\mu}\in\mathrm U(1)
\]
is a parallel unit frame of $E_\mu|_{U_j}$, and $\lambda_{j,\mu}$ is constant.
Extend it to a parallel frame of $\widetilde E_\mu|_{V_j}$ and replace the coefficients by
\[
 (P_{j,\mu},h_{j,\mu})\longmapsto
 (\lambda_{j,\mu}^{-1}P_{j,\mu},\lambda_{j,\mu}^{-1}h_{j,\mu}).
\]
Since $|\lambda_{j,\mu}|=1$, this preserves \eqref{res:normalized-sequence}.
The transition constants of the new frames satisfy
\[
 \epsilon'_{k,\mu}=\tau'_{jk,\mu}\epsilon'_{j,\mu},\qquad
 \tau'_{jk,\mu}=\tau_{jk,0}e^{\ell_{j,\mu}-\ell_{k,\mu}}
 \to\tau_{jk,0}\quad\text{as }\mu\to\infty,
\]
and thus converge to those of $E_0$. We henceforth omit the primes.

In these frames, Montel's theorem gives a subsequence along which $h_{j,\mu}$ converges locally uniformly on $U_j$.
Define $\gamma_\mu:=\{(U_j\cap U_k,\gamma_{jk,\mu})\}_{j,k\in J}$ by
$\gamma_{jk,\mu}=(\tau_{jk,\mu}P_{k,\mu}-P_{j,\mu})|_Y$.
By \eqref{res:gamma-bound}, $\gamma_{jk,\mu}\to0$ as $\mu\to\infty$ uniformly on $U_j\cap U_k^*$.
At each point, comparison on an inner set $U_k^*$ containing it shows that the limits glue to a global holomorphic section $h_0$ of $E_0$.
Uniform convergence on $\overline{U_j^*}\Subset U_j$ and $\|h_\mu\|_{\mathcal U^*}=1$ give
$\max_Y|h_0|=1$.
Hence $E_0$ is trivial, and taking $h_0$ as a global unit frame gives
\begin{equation}\label{res:montel-limit}
 \begin{aligned}
 h_{j,\mu}&\longrightarrow1\quad\text{locally uniformly on $U_j$},\\
 E_\mu&\longrightarrow\mathbb I_Y\quad\text{in the natural topology of the character group}
 \end{aligned}
 \qquad\text{as }\mu\to\infty.
\end{equation}
For all sufficiently large $\mu$, we have $E_\mu\in\operatorname{Pic}^0(Y)$,
and henceforth \eqref{res:flat-gauge} represents the connection on $E_\mu$ itself.
Extend the newly chosen local parallel frames to parallel frames of $\widetilde E_\mu$ on $V_j$, and write
\begin{equation}\label{res:q-sequence}
 q_{j,\mu}=P_{j,\mu}+h_{j,\mu}(z_j),\qquad
 \tau_{jk,\mu}q_{k,\mu}-q_{j,\mu}=O(w_j).
\end{equation}
If $z_j$ ranges over a fixed compact subset and $|w_j|$ has a positive lower bound,
then $q_{j,\mu}\to1$ as $\mu\to\infty$ uniformly.

We next examine the relation between the coefficient bundle $E_\mu$ and the actual pole order.
If $P_\mu=0$, then $h_\mu$ would be a global holomorphic section of the nontrivial bundle $E_\mu$, which is impossible.
Let $m_\mu\ge1$ be the actual pole order of $P_\mu$.
The leading pole coefficient defines a nonzero global holomorphic section of $E_\mu\otimes N_{Y/X}^{m_\mu}$.
Since holomorphic sections of unitary flat bundles are parallel, we obtain an isomorphism of flat bundles
\begin{equation}\label{res:E-normal-power}
 E_\mu\cong N_{Y/X}^{-m_\mu}.
\end{equation}

Let $\iota:Y\hookrightarrow X$ denote the inclusion, and set
\[
 \mathcal A:=\operatorname{Image}\bigl(\iota^*:H^0(X,\Omega_X^1)\to H^0(Y,\Omega_Y^1)\bigr).
\]
If $\eta_\mu\in\mathcal A$, the connection in \eqref{res:flat-gauge} extends to a unitary flat connection
on the smoothly trivial line bundle on $X$.
Taking the dual and using \eqref{res:E-normal-power}, we would obtain a unitary flat extension of $N_{Y/X}^{m_\mu}$,
contrary to \eqref{res:no-flat-extension}.
Thus $\eta_\mu\notin\mathcal A$ for every $\mu\in\mathbb Z_{>0}$.
Decompose $\eta_\mu$ orthogonally with respect to the $L^2(Y)$ inner product on $H^0(Y,\Omega_Y^1)$:
\[
 \eta_\mu=a_\mu+b_\mu,\qquad
 a_\mu\in\mathcal A,\qquad b_\mu\in\mathcal A^\perp\setminus\{0\}.
\]
Then $\|a_\mu\|_{L^2(Y)},\|b_\mu\|_{L^2(Y)}\to0$ as $\mu\to\infty$.
After passing to a subsequence in this finite-dimensional space, we may assume that, in the $L^2(Y)$ norm,
\begin{equation}\label{res:v-limit}
 v_\mu:=\frac{b_\mu}{\|b_\mu\|_{L^2(Y)}}\to v\in\mathcal A^\perp
 \quad\text{as }\mu\to\infty,\qquad \|v\|_{L^2(Y)}=1.
\end{equation}

Before deforming the coefficient bundles, we establish the following injectivity and vanishing statements.

\begin{lemma}\label{res:restriction-injective}
Let $X$ be a connected compact K\"ahler manifold and $Y\subset X$ a connected smooth closed hypersurface of positive dimension.
If the normal bundle $N_{Y/X}$ is unitary flat and non-torsion, then the restriction map induced by the inclusion $\iota:Y\hookrightarrow X$,
\[
 \iota^*:H^0(X,\Omega_X^1)\longrightarrow H^0(Y,\Omega_Y^1),
\]
is injective, and, writing $d=\dim_{\mathbb C}Y$, we have
\begin{equation}\label{res:vanishing}
 H^1(X,\mathcal O_X(-Y))=0,\qquad
 H^d(X,K_X\otimes[Y])=0.
\end{equation}
\end{lemma}
\begin{proof}
Suppose that $\alpha\in H^0(X,\Omega_X^1)$ satisfies $\iota^*\alpha=0$.
Since $X$ is K\"ahler, $\alpha$ is closed. Its periods vanish on a neighborhood $V$ that deformation retracts onto $Y$,
so there exists $f\in\mathcal O_V(V)$ such that $\alpha=df$.
Subtracting a constant, we may assume that $f|_Y=0$.
If the first nonzero normal coefficient of $f$ had degree $m>0$, it would give a nonzero holomorphic section of $N_{Y/X}^{-m}$,
contrary to the non-torsion assumption on the normal bundle.
Thus $f=0$, and the connectedness of $X$ implies $\alpha=0$.

By the Hodge decomposition, $H^1(X,\mathcal O_X)\to H^1(Y,\mathcal O_Y)$ is also injective.
Since $X$ and $Y$ are connected, the exact sequence
$0\to\mathcal O_X(-Y)\to\mathcal O_X\to\iota_*\mathcal O_Y\to0$
gives the first vanishing statement. The second follows from Serre duality
\cite[VI, (7.2), (7.3), pp.~309--310]{D}.
\end{proof}

For $a\in\mathcal A$, Lemma~\ref{res:restriction-injective} uniquely determines
$\widetilde a\in H^0(X,\Omega_X^1)$ with $\iota^*\widetilde a=a$.
Let $F_a$ denote the unitary flat line bundle on $X$ obtained by equipping the smoothly trivial line bundle
with the connection $d-(\overline{\widetilde a}-\widetilde a)\wedge$.
The connection on $E_\mu\otimes F_{a_\mu}|_Y$ is then $d+(\bar b_\mu-b_\mu)\wedge$.

Shrink $V$ to a smooth tubular neighborhood given by the normal exponential map of the fixed metric,
and write $\pi:V\to Y$ for its projection.
Let $V_\varepsilon\Subset V$ be the neighborhood corresponding to the disc bundle of radius $\varepsilon>0$,
and equip $\partial V_\varepsilon$ with the boundary orientation.
Parallel transport along the normal discs identifies
$\widetilde E_\mu\otimes F_{a_\mu}|_V$ with the pullback of $E_\mu\otimes F_{a_\mu}|_Y$.
In its global unit frame, the connection is
\begin{equation}\label{res:product-connection}
 \nabla_\mu=d+\pi^*(\bar b_\mu-b_\mu)\wedge.
\end{equation}
We henceforth use the coefficient expressions in this frame.

\Needspace{18\baselineskip}
We derive the contradiction in the following three steps.
\begin{description}[leftmargin=4.3em,labelwidth=3.5em,itemsep=5pt]
\item[Step 1]
For sufficiently small $a\in\mathcal A$, construct an $F_a$-valued $(d+1,d-1)$-form $\Xi_a$ on $X\setminus Y$
that is closed for the flat connection and has at most a simple pole along $Y$.
Choose its residue at $a=0$ to be a smooth $(d,d-1)$-form $\theta_0$ on $Y$
satisfying $\int_Y\bar v\wedge\theta_0=1$.

\item[Step 2]
Construct a $(2d)$-form $A_\mu$ on $V\setminus Y$, expressed in the above global unit frame,
such that the $(2d+1)$-form $B_\mu:=\nabla_\mu A_\mu$ extends smoothly to all of $V$ and
\[
 A_\mu\longrightarrow\Xi_0\ \text{on }\partial V_\varepsilon,\qquad
 B_\mu\longrightarrow0\ \text{on }\overline{V_\varepsilon}
 \qquad\text{as }\mu\to\infty.
\]
Both convergences are uniform.

\item[Step 3]
Use Stokes' theorem to obtain
$\int_{\partial V_\varepsilon}\pi^*(\bar v-v)\wedge\Xi_0=0$,
contradicting the nonzero pairing with the residue chosen in Step 1.
\end{description}

In Step 1, we use $v\in\mathcal A^\perp\setminus\{0\}$, the residue exact sequence, and Serre duality
to choose a Dolbeault class on $X$ whose residue pairs to $1$.
We then use \eqref{res:vanishing} to deform its representative to match the coefficient bundle $F_a$.
In Step 2, we use the convergence of $q_{j,\mu}=P_{j,\mu}+h_{j,\mu}(z_j)$ to $1$ on fixed circles
and the fact that the differences $O(w_j)$ on overlaps cancel the simple pole of $\Xi_a$.
Finally, we apply Stokes' theorem on the boundary and in the interior,
divide by the norm of $b_\mu$, which occurs on both sides, and take the limit.

\subsubsection{Step 1: Construction of $\theta_0$ and $\Xi_a$}\label{res:step1}

For the canonical bundles $K_X,K_Y$, write the residue map as
\[
 \operatorname{Res}_Y:H^{d-1}(X,K_X\otimes[Y])\longrightarrow H^{d-1}(Y,K_Y).
\]
It is induced by the sheaf morphism sending a meromorphic top form
$(dw_j/w_j)\wedge\alpha$, with at most a simple pole along $Y$, to its residue $\alpha|_Y$.

\begin{lemma}\label{res:residue-lemma}
For $v$ in \eqref{res:v-limit}, there exists
$\xi_0\in H^{d-1}(X,K_X\otimes[Y])$ such that every smooth $(d,d-1)$-form $\theta_0$ on $Y$
representing its residue class $\operatorname{Res}_Y\xi_0$ satisfies
\begin{equation}\label{res:theta-pairing}
 \int_Y\bar v\wedge\theta_0=1.
\end{equation}
\end{lemma}
\begin{proof}
The residue exact sequence and \eqref{res:vanishing} give
\[
 H^{d-1}(X,K_X\otimes[Y])\longrightarrow H^{d-1}(Y,K_Y)
 \longrightarrow H^d(X,K_X)\longrightarrow0.
\]
By the naturality of Serre duality, the last nonzero map is dual to
$H^1(X,\mathcal O_X)\to H^1(Y,\mathcal O_Y)$.
Under the Hodge identification
\[
 H^1(Y,\mathcal O_Y)\cong\overline{H^0(Y,\Omega_Y^1)},
\]
the image of the residue map is the annihilator of $\overline{\mathcal A}$.
Since $v\in\mathcal A^\perp\setminus\{0\}$, we can choose a class for which the integral is $1$.
As $\bar v$ is closed, this integral is independent of the choice of Dolbeault representative.
\end{proof}

Fix $\xi_0$ as in Lemma~\ref{res:residue-lemma}, and choose a smooth
$K_X\otimes[Y]$-valued $(0,d-1)$-Dolbeault representative $\sigma_0$.
We identify $K_X\otimes[Y]\otimes F_a$-valued $(0,q)$-forms
with $[Y]\otimes F_a$-valued $(d+1,q)$-forms.
Using the smooth global unit frame of $F_a$ to identify the underlying smooth bundles,
write the Dolbeault operator of $K_X\otimes[Y]\otimes F_a$ as
\[
 \bar\partial_a=\bar\partial-\overline{\widetilde a}\wedge.
\]
Fix a smooth Hermitian metric on $K_X\otimes[Y]$,
and use the K\"ahler metric on $X$ and the flat metric on $F_a$ to define the adjoint $\bar\partial_a^*$.
Let the Dolbeault Laplacian on smooth $K_X\otimes[Y]\otimes F_a$-valued $(0,d)$-forms on $X$ be
\[
 \Box_{a,d}:=\bar\partial_a\bar\partial_a^*+\bar\partial_a^*\bar\partial_a.
\]
By \eqref{res:vanishing} and Dolbeault--Hodge theory
\cite[VI, (7.2)]{D}, we have $\Ker\Box_{0,d}=0$.
Hence, for $a$ sufficiently small, the inverse
$G_{a,d}:=\Box_{a,d}^{-1}$ exists and depends smoothly on $a$
\cite[\S7.1, Theorems~7.3 and~7.6]{Kod}.
Set
\[
 \sigma_a:=\sigma_0-\bar\partial_a^*G_{a,d}\bar\partial_a\sigma_0.
\]
This is a smooth $K_X\otimes[Y]\otimes F_a$-valued $(0,d-1)$-form on $X$.
Since $\bar\partial_a\sigma_0$ is $\bar\partial_a$-exact, the Hodge decomposition gives
$\bar\partial_a\bar\partial_a^*G_{a,d}\bar\partial_a\sigma_0
=\bar\partial_a\sigma_0$, and hence
\[
 \bar\partial_a\sigma_a=0,\qquad
 \sigma_a\longrightarrow\sigma_0\quad\text{in }C^\infty
 \qquad\text{as }a\to0.
\]
For the latter convergence, we used $\bar\partial_a\sigma_0=-\overline{\widetilde a}\wedge\sigma_0$.

We write $\Xi_a$ for $\sigma_a$ regarded as an $F_a$-valued $(d+1,d-1)$-form
on $X\setminus Y$ with at most a simple pole along $Y$.
Locally,
\begin{equation}\label{res:Xi}
 \Xi_a=\frac{dw_j}{w_j}\wedge\alpha_{j,a},
 \qquad \alpha_{j,a}\text{ is a smooth $F_a$-valued $(d,d-1)$-form}.
\end{equation}
Since $\bar\partial_a\sigma_a=0$ and the holomorphic degree is maximal,
we have $\nabla_{F_a}\Xi_a=0$ for the flat connection of $F_a$.
Define $\theta_0:=\operatorname{Res}_Y\Xi_0$, that is, $\theta_0=\alpha_{j,0}|_Y$ locally.
This is a smooth $(d,d-1)$-representative of $\operatorname{Res}_Y\xi_0$,
so Lemma~\ref{res:residue-lemma} gives \eqref{res:theta-pairing}.

\subsubsection{Step 2: Construction of $A_\mu$ and $B_\mu$}\label{res:step2}

Choose a smooth partition of unity $\{\chi_j\}_{j\in J}$ on $V$
subordinate to the cover $\{V_j\cap V\}_{j\in J}$,
with each support closed and contained in the corresponding $V_j\cap V$.
On $V\setminus Y$, set
\[
 A_\mu:=\sum_j\chi_j\,q_{j,\mu}\epsilon_{j,\mu}\otimes\Xi_{a_\mu},
 \qquad B_\mu:=\nabla_\mu A_\mu.
\]
The forms $A_\mu,B_\mu$ are $\widetilde E_\mu\otimes F_{a_\mu}|_V$-valued
$(2d)$- and $(2d+1)$-forms, respectively;
we express them below in the global unit frame of \eqref{res:product-connection}.
Since the holomorphic degree of $\Xi_{a_\mu}$ is maximal,
$dq_{j,\mu}\wedge\Xi_{a_\mu}=0$, and each local form
$q_{j,\mu}\epsilon_{j,\mu}\otimes\Xi_{a_\mu}$ is $\nabla_\mu$-closed.
Thus, on $V_k\cap V$, the identity $\sum_jd\chi_j=0$ gives
\begin{equation}\label{res:B-differences}
 B_\mu=\sum_jd\chi_j\wedge
 \bigl(q_{j,\mu}\epsilon_{j,\mu}-q_{k,\mu}\epsilon_{k,\mu}\bigr)\otimes\Xi_{a_\mu}.
\end{equation}
By \eqref{res:q-sequence}, the difference in parentheses is $O(w_k)$
and cancels the simple pole of $\Xi_{a_\mu}$.
Hence $B_\mu$ extends smoothly to all of $V$.
Flatness gives $\nabla_\mu B_\mu=0$ on $V\setminus Y$, and after extension the identity
\begin{equation}\label{res:B-closed}
 dB_\mu+\pi^*(\bar b_\mu-b_\mu)\wedge B_\mu=0
\end{equation}
holds on all of $V$.

We next examine the behavior of $A_\mu|_{\partial V_\varepsilon}$ and $B_\mu|_{\overline{V_\varepsilon}}$ as $\mu\to\infty$. Define the holomorphic function on each overlap by
\[
 r_{jk,\mu}:=\frac{\tau_{jk,\mu}q_{k,\mu}-q_{j,\mu}}{w_j}.
\]
Cover the overlaps relevant to $\overline{V_\varepsilon}$ and the supports of the partition
by finitely many coordinate polydiscs, each of which has a slightly larger polydisc contained in the same overlap.
On their fixed outer circles $|w_j|=\delta>0$, the quantity $|w_k|$ also has a positive lower bound.
Thus \eqref{res:montel-limit} and \eqref{res:normalized-sequence} imply that
$q_{j,\mu},q_{k,\mu},\tau_{jk,\mu}\to1$ as $\mu\to\infty$ uniformly there.
It follows that $r_{jk,\mu}\to0$ uniformly on the outer circles.
By the maximum principle and interior Cauchy estimates, this convergence holds in $C^\infty$
also on compact subsets meeting $Y$.
Because we estimate the holomorphically extended differences, the pole orders do not enter the estimate constants.

Equation~\eqref{res:B-differences} and $\sigma_{a_\mu}\to\sigma_0$ give
$B_\mu\to0$ uniformly on $\overline{V_\varepsilon}$.
Since $\partial V_\varepsilon\cap\operatorname{supp}\chi_j$ is a compact subset of $V_j\setminus Y$,
$|w_j|$ has a positive lower bound there.
Thus \eqref{res:normalized-sequence} and \eqref{res:montel-limit} imply that
$q_{j,\mu}\to1$ uniformly on this set as $\mu\to\infty$.
The coefficients of the tensor products of $\epsilon_{j,\mu}$ with the fixed smooth unit frame of $F_{a_\mu}$,
expressed in the global frame of \eqref{res:product-connection}, likewise tend uniformly to $1$.
Consequently,
\begin{equation}\label{res:AB-limit}
 A_\mu\longrightarrow\Xi_0\ \text{on }\partial V_\varepsilon,\qquad
 B_\mu\longrightarrow0\ \text{on }\overline{V_\varepsilon}
 \qquad\text{as }\mu\to\infty
\end{equation}
uniformly.

\subsubsection{Step 3: A contradiction by Stokes' theorem}\label{res:step3}

\begin{proof}[Proof of Proposition~\ref{res:uniform}]
If the proposition were false, \S\ref{res:countersequence} would give a sequence satisfying
\eqref{res:normalized-sequence}. Use the forms constructed in Steps 1--2.
Since $B_\mu$ is smooth on all of $V_\varepsilon$,
Stokes' theorem and \eqref{res:B-closed} give
\[
 \int_{\partial V_\varepsilon}\pi^*(\bar b_\mu-b_\mu)\wedge A_\mu
 =\int_{\partial V_\varepsilon}B_\mu-\int_{\partial V_\varepsilon}dA_\mu
 =\int_{V_\varepsilon}dB_\mu
 =-\int_{V_\varepsilon}\pi^*(\bar b_\mu-b_\mu)\wedge B_\mu.
\]
The second equality uses $\int_{\partial V_\varepsilon}dA_\mu=0$.
Divide both sides by $\|b_\mu\|_{L^2(Y)}>0$ and let $\mu\to\infty$.
By \eqref{res:v-limit} and \eqref{res:AB-limit}, we obtain
\begin{equation}\label{res:boundary-zero}
 \int_{\partial V_\varepsilon}\pi^*(\bar v-v)\wedge\Xi_0=0.
\end{equation}

Since $\bar v-v$ and $\Xi_0$ are closed, this integral is independent of $\varepsilon>0$.
Letting $\varepsilon\downarrow0$ extracts the residue in \eqref{res:Xi}.
Indeed, the differential of the normal exponential map in the normal directions is complex linear along the zero section.
If $t$ is the angular parameter of the positively oriented normal circle, the leading term of $dw_j/w_j$ is $\sqrt{-1}\,dt$.
The terms of $\alpha_{j,0}$ containing $d\bar w_j$ tend to zero with the radius,
while its tangential terms converge to $\theta_0$.
The boundary orientation and \eqref{res:theta-pairing} therefore give
\[
 \int_{\partial V_\varepsilon}\pi^*(\bar v-v)\wedge\Xi_0
 =-2\pi\sqrt{-1}\int_Y(\bar v-v)\wedge\theta_0
 =-2\pi\sqrt{-1}.
\]
Here $v\wedge\theta_0=0$ by bidegree.
This contradicts \eqref{res:boundary-zero}, so there exist common constants $C,\rho>0$ such that
$\|h\|_{\mathcal U^*}\le C\|P\|_{\mathcal U\times S_\rho^1}$.
The proposition follows from \eqref{res:inner-to-outer}.
\end{proof}

\Needspace{8\baselineskip}
\subsection{Proofs of the theorem and corollary}\label{sec:hyp-proof}

\begin{proof}[Proof of Corollary~\ref{hyp:linearization}]
 By the reduction in \S\ref{sec:outline}, we may assume \eqref{res:no-flat-extension}.
 Using the constants $C,\rho$ of Proposition~\ref{res:uniform}, define
 the power series $B(t)=\sum_{m\ge1}B_mt^m$ \mbox{with $B(0)=0$ by}
 \begin{equation}\label{hyp:quadratic-majorant}
 B(t)=2B(t)^2+\frac t\rho B(t)+C\frac t\rho.
 \end{equation}
 After moving all terms to the left, the partial derivative with respect to $B$ at $(t,B)=(0,0)$ is $1$.
 The analytic implicit function theorem therefore gives a positive radius of convergence for $B$.
 Comparing coefficients gives $B_1=C/\rho$;
 each higher coefficient is a nonnegative combination of the lower coefficients.
 Hence $B_m\ge0$.
 Moreover, \eqref{hyp:quadratic-majorant} is equivalent to
 \[
 B=\frac{B^2+Ct/\rho}{1-B-t/\rho}.
 \]

 Using the unique formal coefficients of Lemma~\ref{hyp:formal},
 we prove by induction that the following holds for every integer $\mu\ge2$:
 \[
 \text{\bfseries (Assertion)}_\mu:\qquad
 \max_j\sup_{U_j}|F_{j,\nu}|\le B_{\nu-1}
 \quad(2\le\nu\le\mu).
 \]
 Once this is proved, the correction part of \eqref{eq:inverse-additive} is bounded by
 $|u_j|B(|u_j|)$ and hence converges.
 The initial case $\mu=2$ follows from
 $M_1\le C/\rho=B_1$, obtained in \S\ref{sec:outline}.

 Assume $\text{\bfseries (Assertion)}_\mu$ and prove
 $\text{\bfseries (Assertion)}_{\mu+1}$.
 Using $M_\nu$ from \eqref{hyp:coefficient-norm}, set
 \[
 A_{\mu-1}(t)=\sum_{\nu=1}^{\mu-1}M_\nu t^\nu.
 \]
 By the induction hypothesis, every coefficient of this polynomial is at most the corresponding coefficient of $B(t)$.
 For $P_{j,\mu},Q_{j,\mu}$ in Lemma~\ref{hyp:laurent}, set
 $P_\mu=\{(V_j,P_{j,\mu})\}_{j\in J}$.
 Estimating the coefficients of the products in absolute value gives
 \begin{align*}
 \|P_\mu\|_{\mathcal U\times S_{\rho}^1}
 &\le\sum_{\ell=1}^{\mu}\frac{\rho^{-\ell}}{\ell}
       [t^{\mu-\ell}](1+A_{\mu-1}(t))^\ell,\\
 \max_j\sup_{U_j}|Q_{j,\mu}|
 &\le[t^\mu]\sum_{k=2}^{\mu}\frac{A_{\mu-1}(t)^k}{k}.
 \end{align*}
 Since $E=N_{Y/X}^{-\mu}$ is nontrivial, the gluing relation \eqref{hyp:q-gluing}
 permits an application of Proposition~\ref{res:uniform}.
 Writing $c_\mu=\{(U_j,c_{j,\mu})\}_{j\in J}$, we obtain
 \[
 \|c_\mu\|_{\mathcal U}\le C \|P_\mu\|_{\mathcal U\times S_{\rho}^1}.
 \]
 Since $c_{j,\mu}=F_{j,\mu+1}+Q_{j,\mu}$,
 \[
 M_\mu\le C \|P_\mu\|_{\mathcal U\times S_{\rho}^1}+\max_j\sup_{U_j}|Q_{j,\mu}|.
 \]

 Write $\preceq$ for coefficientwise inequality between power series with nonnegative coefficients.
 Since $A=A_{\mu-1}(t)$ has zero constant term,
 \[
 1+A\preceq\frac1{1-A},\qquad
 \sum_{\ell\ge1}\left(\frac{t/\rho}{1-A}\right)^\ell
 =\frac{t/\rho}{1-A-t/\rho}.
 \]
 Using $1/\ell\le1$, $1/k\le1$, and the geometric series formula in the two estimates above,
 which follow from \eqref{hyp:principal-formula} and \eqref{hyp:known-polynomial}, we obtain
 \begin{align*}
 M_\mu
 &\le[t^\mu]\left\{
 C\frac{t/\rho}{1-A-t/\rho}+\frac{A^2}{1-A}\right\}\\
 &\le[t^\mu]\frac{A^2+Ct/\rho}{1-A-t/\rho}
 \le[t^\mu]\frac{B(t)^2+Ct/\rho}{1-B(t)-t/\rho}
 =B_\mu .
 \end{align*}
 The last inequality uses $A\preceq B$.
 This proves $\text{\bfseries (Assertion)}_{\mu+1}$ and completes the induction.

 Thus there exist $A_0,B_0>0$ such that
 \[
 \max_j\sup_{U_j}|F_{j,m+1}|\le B_m\le A_0B_0^m
 \qquad(m\ge1).
 \]
 The series \eqref{eq:inverse-additive} converges with a common positive radius in $u_j$,
 and its derivative with respect to $u_j$ at the origin is $1$.
 By the inverse function theorem, we obtain a system of holomorphic defining functions near $Y$ satisfying
 \[
 w_j=u_j+\sum_{\mu\ge2}F_{j,\mu}(z_j)u_j^\mu
 \]
 (see also \cite[Lemma~3.5]{K3}).
 Their Taylor expansions agree with the formal solution, so $t_{jk}u_k=u_j$.
 The local frames $1/u_j$ of the divisor line bundle $[Y]$ have transition relation
 $1/u_k=t_{jk}/u_j$; hence $[Y]$ is unitary flat on a neighborhood of $Y$.
\end{proof}

\begin{proof}[Proof of Theorem~\ref{main:linearization}]
 This follows from Corollary~\ref{hyp:linearization} and Proposition~\ref{red:to-hypersurface}.
\end{proof}

\section{Semipositivity and applications to del Pezzo manifolds}\label{ci:semipositive}\label{sec:delpezzo}

\begin{corollary}\label{main:semipositive}
 Under the assumptions of Theorem~\ref{main:linearization}, the line bundle $L\to X$ is semipositive.
\end{corollary}
\begin{proof}
 Let $h_0$ be the flat metric on a neighborhood $V$ of $Y$ supplied by Theorem~\ref{main:linearization}.
 For a local frame $e$, write $s^\lambda=f^\lambda e$, and define
 a smooth semipositive metric $h_{\mathrm B}$ on $X\setminus Y$ by
 \[
 |e|_{h_{\mathrm B}}^2=\left(\sum_{\lambda=1}^r|f^\lambda|^2\right)^{-1}.
 \]
 Since $(h_{\mathrm B}/h_0)(p)=(\sum_\lambda|s^\lambda(p)|_{h_0}^2)^{-1}\to+\infty$
 as $p\to Y$, the regularized minimum construction of \cite[\S5]{K2}
 glues $h_{\mathrm B}$ with a constant multiple of $h_0$.
 The resulting metric is semipositive on $X$ and flat near $Y$.
\end{proof}

We now consider the blow-up at a point of a del Pezzo manifold of degree $1$ from \S\ref{prelim:delpezzo}.
We first treat the case where $L|_Y$ is torsion, using Kodaira vanishing and the lifting of sections.
Let $X_k$ be the strict transform of $V_k$, and set
\begin{equation}\label{dp:flag}
 Y=X_1\subset X_2\subset\cdots\subset X_n=X,\qquad L_k=L|_{X_k}.
\end{equation}
For $k\ge2$, we have $X_k\cong\operatorname{Bl}_qV_k$,
and $X_{k-1}$ is the divisor defined by a section of $L_k$.
For the inclusion $i_{k-1,k}\colon X_{k-1}\hookrightarrow X_k$ and an integer $a$, we use the exact sequence
\begin{equation}\label{dp:flag-seq}
 0\to\mathcal O_{X_k}(L_k^{a-1})
 \to\mathcal O_{X_k}(L_k^a)
 \to(i_{k-1,k})_*\mathcal O_{X_{k-1}}(L_{k-1}^a)\to0.
\end{equation}

\begin{lemma}\label{dp:cohomology}
 Work in the setting of \S\ref{prelim:delpezzo}, with the notation of \eqref{dp:flag}.
 If $L_1=L|_Y$ is torsion of order $\ell$, then
 \[
 H^1(X_k,L_k^a)=0\qquad(2\le k\le n,\ 0\le a<\ell).
 \]
\end{lemma}
\begin{proof}
 For $k\ge2$, the anticanonical bundle $K_{V_k}^{-1}\cong F_k^{k-1}$ is ample,
 so the Kodaira vanishing theorem gives $H^1(V_k,\mathcal O_{V_k})=0$ \cite[VII, (3.3), p.~334]{D}.
 Blowing up a point gives
 $H^1(X_k,\mathcal O_{X_k})\cong H^1(V_k,\mathcal O_{V_k})$,
 proving the case $a=0$.
 For $1\le a<\ell$, Serre duality on the elliptic curve gives
 $H^1(Y,L_1^a)\cong H^0(Y,L_1^{-a})^*=0$.
 Apply the exact sequence obtained from \eqref{dp:flag-seq},
 \[
 H^1(X_k,L_k^{a-1})\longrightarrow H^1(X_k,L_k^a)
 \longrightarrow H^1(X_{k-1},L_{k-1}^a),
 \]
 inductively on $a$, and for each $a$ in the order $k=2,3,\ldots,n$.
 The vanishing of both end terms proves the claim.
\end{proof}

\begin{proposition}\label{dp:torsion-semiample}
 In the setting of \S\ref{prelim:delpezzo}, if $L|_Y$ is torsion of order $\ell$,
 then $L^\ell$ is generated by global sections.
 Moreover, $L$ is unitary flat near $Y$, and $(Y,X)$ is of infinite type.
\end{proposition}
\begin{proof}
 Lemma~\ref{dp:cohomology} and \eqref{dp:flag-seq} show that
 \[
 H^0(X_k,L_k^\ell)\longrightarrow H^0(X_{k-1},L_{k-1}^\ell)
 \]
 is surjective for every $k\ge2$.
 Thus the nowhere vanishing section $1$ of $L_1^\ell$ lifts along
 \eqref{dp:flag} to $\sigma\in H^0(X,L^\ell)$.
 Away from $Y$, at least one of $(s^1)^\ell,(s^2)^\ell,\ldots,(s^r)^\ell$ is nonzero,
 so these sections together with $\sigma$ generate $L^\ell$.
 Near $Y$, the section $\sigma$ is nonzero. Taking its local $\ell$-th roots as frames,
 we obtain transition functions of $L$ that are $\ell$-th roots of unity.
 The components of $s^\lambda$ in these flat frames glue linearly,
 so $(Y,X)$ is of infinite type.
\end{proof}

\begin{proof}[Proof of Corollary~\ref{main:delpezzo}]
 If $L|_Y$ is non-torsion, Serre duality on the elliptic curve gives
 $H^1(Y,(L|_Y)^{-m})=0$ for $m\ge1$.
 By \eqref{dp:normal-canonical} and \cite[Lemma~3.4]{K2}, the pair $(Y,X)$ is of infinite type.
 Applying Theorem~\ref{main:linearization} and Corollary~\ref{main:semipositive},
 we find that $L$ is unitary flat near $Y$ and semipositive on $X$.
 The torsion case follows from Proposition~\ref{dp:torsion-semiample} and Corollary~\ref{main:semipositive}.
 Equip $K_X^{-1}\cong L^r$ with the $r$-th tensor power of the resulting metric to obtain the conclusion.
\end{proof}

\end{document}